\documentclass[10pt,twoside,a4paper,english,reqno]{amsart}

\usepackage[utf8]{inputenc}
\usepackage[T1]{fontenc}
\usepackage{epsfig,amscd,caption,a4wide}
\usepackage{amssymb,amsthm,amsmath,amsfonts,mathrsfs}
\usepackage{bm,latexsym,enumitem,dsfont,tabularx,graphicx,url}
\usepackage{stmaryrd,subcaption}
\usepackage{algorithm,algpseudocode}
\usepackage{nicefrac,microtype,upref,doi,footmisc}
\usepackage[normalem]{ulem}
\usepackage[svgnames]{xcolor}
\usepackage{tikz}
\usepackage{hyperref}
\usepackage{orcidlink}
\usepackage{booktabs}
\graphicspath{{figures/}}

\hypersetup{
    colorlinks=true,
    linkcolor=blue,
    filecolor=red,
    urlcolor=blue,
    citecolor=red
}

\theoremstyle{plain}
\newtheorem{theorem}{Theorem}[section]
\newtheorem{proposition}[theorem]{Proposition}

\newtheorem{remark}[theorem]{Remark}

\numberwithin{equation}{section}

\algrenewcommand\algorithmicrequire{\textbf{Require:}}
\algrenewcommand\algorithmicensure{\textbf{Ensure:}}
\algrenewcommand\algorithmicfor{\textbf{For}}
\algrenewcommand\algorithmicdo{\textbf{do}}
\algrenewcommand\algorithmicif{\textbf{If}}
\algrenewcommand\algorithmicthen{\textbf{then}}
\algrenewcommand\algorithmicend{\textbf{end}}

\title[Skeleton approximation on thin networks]{Skeleton Approximation and Energy Bounds for Thin Networks}

\author{Mukul Dwivedi\,\orcidlink{0000-0002-5891-2788} \and Andreas Rupp\,\orcidlink{0000-0001-5527-7187}}
\address{Department of Mathematics, Saarland University, Saarbrücken, Germany}
\email{\{mukul.dwivedi;andreas.rupp\}@uni-saarland.de}


\newcommand{\R}{\mathbb{R}}

\newcommand{\norm}[1]{\left\lVert #1\right\rVert}

\DeclareMathOperator{\diam}{diam}
\DeclareMathOperator{\diver}{div}

\begin{document}

\begin{abstract}
In this paper, we derive two-sided bounds for the Dirichlet energy $E$ of steady diffusion in two- and three-dimensional networks of thin straight members connecting junction cores of arbitrary Lipschitz shape. Each junction patch extends along the adjoining members in arms. The cross-section at the end of each arm is a patch interface. On each patch we solve harmonic problems with trial constant interface potentials or trial uniform normal fluxes whose outward totals sum to zero. The patch energies depend on the trial interface data and combine with the member contributions to give two global skeleton problems. Minimizing the potential energy uniquely determines one potential per interface and gives the upper bound $E^+$. Maximizing the flux functional subject to balance at each patch uniquely determines one signed total flux per member and gives the lower bound $E^-$. Thus refining the patch meshes adds no global unknowns. The gap $E^+-E^-$ is equivalent to the best squared gradient error, uniformly in the member width, for continuous patch fields and for conforming discretizations with potential degree $k\geq1$ and Raviart--Thomas order $m\geq k$ on shape-regular meshes. For $E>0$, the continuous relative gap decays exponentially with the ratio of the shortest arm length to the member width. Numerical experiments with conforming finite elements in two and three dimensions, including random networks with up to $908$ different junctions, confirm the predicted rate of decay and give efficiency indices close to $2$.
\end{abstract}

\maketitle

\section{Introduction}\label{sec:intro}

In this paper, we study steady diffusion in a thin network of junctions connected by straight members. Figure \ref{fig:thin-network} shows a planar example with three junctions. We retain the full diffusion equation on a patch around each junction and approximate the potential on the remaining part of each member by an affine function of the axial coordinate. Our aim is to bound the energy of the full diffusion problem at a given member width and to estimate the difference between the upper and lower bounds.

As the width tends to zero, diffusion in narrow tubes and the Neumann spectrum of thin planar strips are related to problems on a graph \cite{FreidlinWentzell1993,RubinsteinSchatzman2001}. The method of asymptotic partial decomposition retains the full equation near each junction and reduces it to one dimension on the remaining part of each tube \cite{Panasenko1998}. For steady diffusion, Amosov and Panasenko \cite{AmosovPanasenko2022} estimated the error introduced by this reduction. For two coaxial tubes joined at a change in radius, one-dimensional models have also been compared with an axisymmetric eigenfunction expansion \cite{MartinSkvortsov2023}. For coupled one- and two-dimensional elliptic problems, an $L^2$ error estimate for a finite volume approximation was proved in \cite{Viallon2015}. Interface conditions that match the one-dimensional value to the cross-sectional mean on the junction side were studied in \cite{PanasenkoViallon2022}. These works estimate the error of the reduced model a priori, with constants that are not computed.

Computable estimates of modelling errors go back to hierarchic models on thin domains \cite{BabuskaSchwab1996,Schwab1996plate,Ainsworth1998}. Guaranteed bounds for dimension reduction errors on thin domains, based on functional a posteriori estimates, were derived in \cite{RepinSauterSmolianski2004} and are presented systematically in \cite{RepinSauter2020}. Related estimates for mixed-dimensional elliptic problems were obtained in \cite{Varela2023mixeddim}. These results concern a single thin domain or a fixed coupling of a lower-dimensional model to a bulk domain. Network models with fully resolved junctions and hybrid discretizations on the skeleton of a network have been studied in \cite{Rupp2022hypergraph,HauckMalqvistRupp2025timoshenko}. To our knowledge, guaranteed two-sided bounds for the energy of a network model with resolved junctions, whose width is provably equivalent to the error uniformly in the member width and in the shape of the junction cores, have not been available.

In the heat conduction model, the potential $u$ is the steady temperature of a material with unit conductivity. The heat flux is the vector field $-\nabla u$ given by Fourier's law. The faces at the free ends of the network form the Dirichlet boundary $\Gamma_D$, and a constant temperature is prescribed on each Dirichlet face. The remaining exterior boundary is the Neumann boundary $\Gamma_N$, where the normal heat flux is zero. A cross-section of a straight member is a slice perpendicular to its axis. It is a line segment in two dimensions and a planar region in three dimensions. The integral of the normal heat flux over a cross-section gives the signed rate of heat flow through it. Since there are no internal heat sources and no heat leaves through the side walls, this rate is the same at every cross-section when measured in a fixed axial direction. Let $t$ denote distance in this direction, $\overline u_e(t)$ the mean temperature on the cross-section, and $|\Gamma_e|$ its measure. Integrating the axial component of $-\nabla u$ over the cross-section gives the total heat flow $-|\Gamma_e|\overline u_e'(t)$. Since both the total heat flow and $|\Gamma_e|$ are constant along the member, the exact mean temperature is affine in $t$. This motivates our approximation outside the junction patches, where we represent the temperature by one value on each cross-section and let this value vary affinely along the member.

Near a junction, heat may enter through one member and leave through several others. The exact temperature may therefore vary across the width of a member near its attachment to the junction. To allow for this variation, we retain the full diffusion equation on the junction core and on a portion of each member that meets it. Each such portion is called an arm. The core and its arms together form the junction patch. In Figure \ref{fig:thin-network}, the dashed line at the outer end of each arm marks the interface with the one-dimensional approximation.

The potential and flux approximations give two finite-dimensional problems on the network. For the potential, we assign one unknown value to each patch interface. Once the interface values are fixed, linear interpolation gives the potential on each remaining member part. On each patch, the harmonic potential with these interface values and zero normal derivative on the exterior boundary minimizes the patch energy. Minimizing the sum of the member and patch energies over the interface values gives an upper bound for the exact energy. For the flux, we assign one signed total flux to each member and impose balance at every patch. For fixed balanced totals, a local Neumann problem gives the flux of least energy on each patch. Maximizing the flux functional over the balanced member totals gives a lower bound.

The Prager--Synge identity expresses the difference between the two bounds in terms of the potential gradient and the flux \cite{PragerSynge1947,BartelsKaltenbach2024}. For elliptic diffusion problems, the same identity gives error estimates from locally reconstructed Raviart--Thomas fluxes \cite{CaiZhang2012}. For the Poisson problem, equilibrated fluxes give locally efficient error estimates with constants independent of the polynomial degree \cite{BraessPillweinSchoeberl2009,ErnVohralik2015}. On tetrahedral vertex patches, polynomial flux extensions with prescribed divergence and jumps in the normal component also satisfy stability bounds independent of the polynomial degree \cite{ErnVohralik2020}. In our discrete analysis, we subtract a field with the prescribed patch boundary flux and apply \cite[Proposition 5.1]{ErnGudiSmearsVohralik2022} to the resulting field with zero normal trace. Adding back the boundary flux field gives a discrete flux with zero divergence and the required normal component on the patch boundary.

Section \ref{sec:energy-results} establishes the following results.
\begin{enumerate}[label=\textup{(\roman*)},leftmargin=*]
\item \textbf{Two-sided energy bounds and local error indicators.} For every admissible network potential $v$ and flux $\sigma$, their upper and lower bounds enclose the exact energy $E$. The difference between the bounds equals $\int_{\Omega_\varepsilon}|\sigma+\nabla v|^2\,dx$. Splitting this integral over the junction patches and the remaining member parts gives a computable contribution from each region.
\item \textbf{Efficiency of the continuous energy bounds.} Let $E^+$ and $E^-$ denote the optimal upper and lower bounds. We bound $E^+-E^-$ by $C$ times the best squared gradient error among admissible network potentials. The constant $C$ is independent of the member width, the size and shape of the junction cores, and the number and arrangement of the members.
\item \textbf{Efficiency of the discrete energy bounds.} We bound the discrete energy gap $E_h^+-E_h^-$ by $C$ times the best squared gradient error in the discrete potential space. For potential degree $k\geq1$ and Raviart--Thomas order $m\geq k$, the constant is independent of the mesh size and the polynomial degrees on uniformly shape-regular patch meshes.
\item \textbf{Exponential decay of the energy gap with arm length.} For continuous patch spaces, we prove $E^+-E^-\leq C E\exp(-2\mu a_{\min}/\varepsilon)$, where $a_{\min}$ is the shortest arm length and $\mu^2$ is the smallest of the first positive Neumann eigenvalues of the reference cross-sections.
\end{enumerate}
The paper is organized as follows. Section~\ref{sec:preliminaries} introduces the diffusion problem, derives the two skeleton problems from the local patch energies, and defines the finite element spaces on the patches. We prove the four results listed above in Section~\ref{sec:energy-results}. Section~\ref{sec:numerics} presents numerical experiments, and Section~\ref{sec:conclusion} gives conclusions and an outlook.
\section{Geometry and variational formulation}\label{sec:preliminaries}

\subsection{The domain and the model problem}
Let $d\in\{2,3\}$ and $\varepsilon>0$. The network $\Omega_\varepsilon\subset\R^d$ is a bounded connected Lipschitz domain formed by finitely many junction cores $K_j$ and straight members indexed by $e$. Each core is a bounded connected Lipschitz domain. Each member is a rotated and translated copy of $\varepsilon S_e\times(0,\ell_e)$, where $\ell_e$ is its length and $S_e\subset\R^{d-1}$ is a bounded connected Lipschitz cross-section of diameter one. Thus the physical cross-section has diameter $\varepsilon$. Each member end either meets a matching face of a core or is a Dirichlet face. The pieces have disjoint interiors, and their closures meet only at the prescribed attachments up to sets of lower dimension. The domain $\Omega_\varepsilon$ is the interior of the union of these closures. The number of member ends at a core is arbitrary. We impose no scaling law on the core diameters.

We denote the patch around $K_j$ by $\omega_j$ and the common length of its arms by $a_j$. Its interior includes the faces where these arms meet the core. If $m_j$ member ends meet $K_j$, we number the outer ends of the arms by $r=1,\ldots,m_j$. Each outer end is an internal cross-section, denoted by $\Gamma_{j,r}$. If both ends of a member meet the same core, they receive distinct local indices. We write $|\Gamma_e|$ for the measure of a cross-section of member $e$. If $\Gamma_{j,r}$ belongs to this member, then
\begin{equation}\label{eq:cross-section-measure}
|\Gamma_{j,r}|=|\Gamma_e|=\varepsilon^{d-1}|S_e|.
\end{equation}
In two dimensions $S_e$ is an interval of length one, so $|\Gamma_e|=\varepsilon$ is a length. In three dimensions $|\Gamma_e|=\varepsilon^2|S_e|$ is an area.

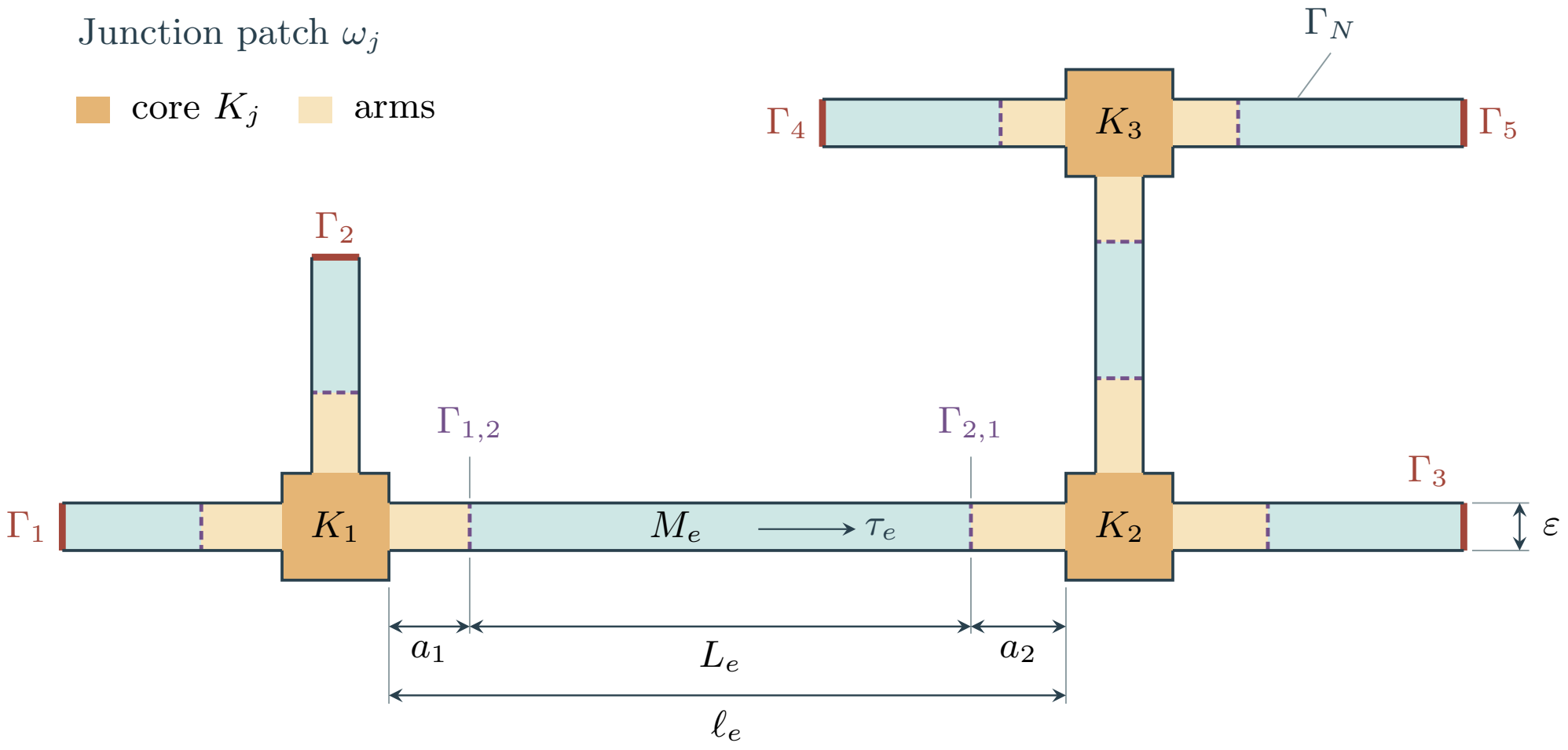
\begin{figure}[!htbp]
\centering
\begin{tikzpicture}[x=1cm,y=1cm,font=\small,
  wall/.style={draw=netInk,line width=.70pt},
  cut/.style={draw=netCut,line width=.92pt,dash pattern=on 2.1pt off 1.25pt},
  dirichlet/.style={draw=netEnd,line width=1.65pt},
  guide/.style={draw=netGuide,line width=.36pt},
  dimen/.style={draw=netInk,<->,>=stealth,line width=.45pt}]
\definecolor{netInk}{HTML}{29404D}
\definecolor{netGuide}{HTML}{8B9BA0}
\definecolor{netCore}{HTML}{E5B575}
\definecolor{netArm}{HTML}{F7E4BD}
\definecolor{netMember}{HTML}{CEE7E5}
\definecolor{netCut}{HTML}{73518A}
\definecolor{netEnd}{HTML}{A3463A}
\def\netchannel#1#2#3#4#5{%
  \begin{scope}[shift={#1},rotate=#2]
    \fill[netMember] (0,-.20) rectangle (#3,.20);
    \fill[netArm] (0,-.20) rectangle (#4,.20);
    \draw[cut] (#4,-.20)--(#4,.20);
    \ifdim#5pt>0pt
      \fill[netArm] ({#3-#5},-.20) rectangle (#3,.20);
      \draw[cut] ({#3-#5},-.20)--({#3-#5},.20);
    \else
      \draw[dirichlet] (#3,-.20)--(#3,.20);
    \fi
    \draw[wall] (0,-.20)--(#3,-.20) (0,.20)--(#3,.20);
  \end{scope}}
\netchannel{(1.55,0)}{180}{1.85}{.68}{0}
\netchannel{(2,.45)}{90}{1.82}{.68}{0}
\netchannel{(2.45,0)}{0}{5.70}{.68}{.80}
\netchannel{(9.05,0)}{0}{2.45}{.80}{0}
\netchannel{(8.60,.45)}{90}{2.50}{.80}{.55}
\netchannel{(8.15,3.40)}{180}{2.05}{.55}{0}
\netchannel{(9.05,3.40)}{0}{2.45}{.55}{0}
\foreach \X/\Y/\sgn/\j in {2/0/1/1,8.6/0/1/2,8.6/3.4/-1/3}{
  \begin{scope}[shift={(\X,\Y)},yscale=\sgn]
    \fill[netCore] (-.45,-.45) rectangle (.45,.45);
    \draw[wall] (-.45,-.20)--(-.45,-.45)--(.45,-.45)--(.45,-.20)
      (-.45,.20)--(-.45,.45)--(-.20,.45)
      (.20,.45)--(.45,.45)--(.45,.20);
  \end{scope}
  \node at (\X,\Y) {$K_{\j}$};}
\node at (4.87,0) {$M_e$};
\draw[->,>=stealth,netInk] (5.56,-.02)--(6.38,-.02)
  node[right,inner sep=2pt] {$\tau_e$};
\foreach \x/\lab in {3.13/{1,2},7.35/{2,1}}{
  \draw[guide] (\x,.24)--(\x,.59);
  \node[above,text=netCut] at (\x,.59) {$\Gamma_{\lab}$};}
\node[left,text=netEnd] at (-.30,0) {$\Gamma_1$};
\node[above,text=netEnd] at (2,2.27) {$\Gamma_2$};
\node[above left,text=netEnd] at (11.50,.22) {$\Gamma_3$};
\node[left,text=netEnd] at (6.10,3.40) {$\Gamma_4$};
\node[right,text=netEnd] at (11.50,3.40) {$\Gamma_5$};
\draw[guide] (10.10,3.61)--(10.38,3.99)
  node[above,text=netInk] {$\Gamma_N$};
\foreach \x/\start/\stop in {2.45/-.51/-1.49,3.13/-.26/-.90,
                             7.35/-.26/-.90,8.15/-.51/-1.49}
  \draw[guide] (\x,\start)--(\x,\stop);
\foreach \u/\v/\lab in {2.45/3.13/a_1,3.13/7.35/L_e,7.35/8.15/a_2}
  \draw[dimen] (\u,-.84)--(\v,-.84) node[midway,below] {$\lab$};
\draw[dimen] (2.45,-1.42)--(8.15,-1.42) node[midway,below] {$\ell_e$};
\draw[guide] (11.57,-.20)--(12.05,-.20) (11.57,.20)--(12.05,.20);
\draw[dimen] (11.97,-.20)--(11.97,.20)
  node[midway,right=2pt] {$\varepsilon$};
\node[anchor=south west,inner sep=0pt,text=netInk] at (-.18,3.98)
  {Junction patch $\omega_j$};
\fill[netCore] (-.18,3.40) rectangle (.10,3.62);
\node[anchor=west] at (.16,3.51) {core $K_j$};
\fill[netArm] (1.69,3.40) rectangle (1.97,3.62);
\node[anchor=west] at (2.03,3.51) {arms};
\end{tikzpicture}
\caption{A planar network with three junctions and members of width $\varepsilon$. Each patch $\omega_j$ consists of a core $K_j$ (ochre) and its arms (pale yellow). The dashed lines separate the patches from the remaining member parts (blue-green). The five red faces form the Dirichlet boundary $\Gamma_D$. The Neumann boundary is $\Gamma_N=\partial\Omega_\varepsilon\setminus\Gamma_D$.}
\label{fig:thin-network}
\end{figure}

The part of member $e$ left after removing its patch arms is denoted by $M_e$, and its length is $L_e$. For a member joining $K_j$ to $K_k$, we have $\ell_e=a_j+L_e+a_k$. For a member joining $K_j$ to a Dirichlet face, we have $\ell_e=a_j+L_e$. In Figure \ref{fig:thin-network}, $L_e$ is measured between the dashed interfaces $\Gamma_{1,2}$ and $\Gamma_{2,1}$, while $\ell_e$ is measured between the facing sides of $K_1$ and $K_2$. We choose an axial unit vector $\tau_e$ on $M_e$ and measure the coordinate $t_e\in(0,L_e)$ in that direction. The patches and the regions $M_e$ partition $\Omega_\varepsilon$ up to their common interfaces.

We use the following assumptions for estimates that are uniform in $\varepsilon$.
\begin{enumerate}[label=\textup{(A\arabic*)},leftmargin=*]
\item The reference cross-sections $S_e$ belong to a fixed finite family.
\item There is a fixed number $a_0>0$ such that $a_j\geq a_0\varepsilon$ for every patch. The ratio $a_j/\varepsilon$ may be arbitrarily large.
\item Each remaining member part satisfies $L_e\geq 2\varepsilon$.
\end{enumerate}
By \textup{(A2)}, each arm contains a strip of length $\min\{a_0,1\}\varepsilon$ next to its interface. By \textup{(A3)}, the two strips of length $\varepsilon$ at the ends of each $M_e$ have disjoint interiors.

We write the Dirichlet boundary as $\Gamma_D=\bigcup_{i=1}^{N_D}\Gamma_i$, where $N_D\geq1$ and $\Gamma_i$ denotes the $i$th Dirichlet face. The prescribed potential $g$ has the constant value $g_i\in\R$ on $\Gamma_i$. The Dirichlet and Neumann portions of the boundary are understood up to sets of surface measure zero. With unit conductivity and no internal source, the potential $u$ satisfies
\begin{equation}\label{eq:model-problem}
-\Delta u=0\quad\text{in }\Omega_\varepsilon,\qquad
u=g\quad\text{on }\Gamma_D,\qquad
\nabla u\cdot n=0\quad\text{on }\Gamma_N,
\end{equation}
where $n$ is the outward unit normal. The Dirichlet energy of $u$ is
\begin{equation}\label{eq:exact-energy}
E=\int_{\Omega_\varepsilon}|\nabla u|^2\,dx=\norm{\nabla u}_{L^2(\Omega_\varepsilon)}^2.
\end{equation}

\subsection{Potential and flux formulations}
All prescribed values of $H^1$ functions are understood as traces. We set
\[
V_g=\{v\in H^1(\Omega_\varepsilon)\mid v=g\text{ on }\Gamma_D\},\qquad
V_0=\{z\in H^1(\Omega_\varepsilon)\mid z=0\text{ on }\Gamma_D\}.
\]
The weak form of \eqref{eq:model-problem} is to find $u\in V_g$ such that
\begin{equation}\label{eq:weak-problem}
\int_{\Omega_\varepsilon}\nabla u\cdot\nabla z\,dx=0\qquad\text{for every }z\in V_0.
\end{equation}
For each Dirichlet face $\Gamma_i$, a linear cutoff on the adjoining member gives a function $\chi_i\in H^1(\Omega_\varepsilon)$ with trace one on $\Gamma_i$ and zero on the other Dirichlet faces, so $w_g=\sum_{i=1}^{N_D}g_i\chi_i$ belongs to $V_g$. Since $\Gamma_D$ has positive surface measure, the Poincar\'e inequality gives coercivity on $V_0$, and the Lax--Milgram theorem applied to $u-w_g\in V_0$ yields a unique solution $u\in V_g$ of \eqref{eq:weak-problem}.

For a Lipschitz domain $D$, let $H(\operatorname{div},D)=\{\sigma\in L^2(D)^d\mid \diver\sigma\in L^2(D)\}$, where $\diver\sigma$ is the distributional divergence. The admissible flux space is
\[
Q=\{\sigma\in H(\operatorname{div},\Omega_\varepsilon)\mid \diver\sigma=0\text{ in }\Omega_\varepsilon,\quad \sigma\cdot n=0\text{ on }\Gamma_N\},
\]
where the boundary condition is understood in the sense of normal traces. The physical flux $-\nabla u$ belongs to $Q$ by \eqref{eq:weak-problem}. For every $\sigma\in Q$ and $z\in V_0$, Green's formula gives $\int_{\Omega_\varepsilon}\sigma\cdot\nabla z\,dx=0$.

For $\sigma\in Q$, we define its total outward flux through $\Gamma_i$ by $\Phi_i=\int_{\Omega_\varepsilon}\sigma\cdot\nabla\chi_i\,dx$. This value is independent of the choice of $\chi_i$, since two such functions differ by an element of $V_0$. When the normal trace is integrable on $\partial\Omega_\varepsilon$, Green's formula gives $\Phi_i=\int_{\Gamma_i}\sigma\cdot n\,ds$. For any $w\in V_g$, taking $z=w-w_g\in V_0$ gives the boundary term in the flux formulation,
\begin{equation}\label{eq:boundary-functional}
\int_{\Omega_\varepsilon}\sigma\cdot\nabla w\,dx=\sum_{i=1}^{N_D}g_i\Phi_i .
\end{equation}

For $v\in V_g$ and $\sigma\in Q$, we define the potential and flux functionals by
\begin{equation}\label{eq:energy-functionals}
\mathcal E^+(v)=\norm{\nabla v}_{L^2(\Omega_\varepsilon)}^2,\qquad
\mathcal E^-(\sigma)=-2\sum_{i=1}^{N_D}g_i\Phi_i-\norm{\sigma}_{L^2(\Omega_\varepsilon)}^2 .
\end{equation}
Every admissible potential gives an upper bound $\mathcal E^+(v)\geq E$, with equality at $v=u$. Every admissible flux gives a lower bound $\mathcal E^-(\sigma)\leq E$, with equality at the physical flux $\sigma=-\nabla u$. Thus the exact energy satisfies
\begin{subequations}\label{eq:full-variational-principles}
\begin{align}
E&=\min_{v\in V_g}\mathcal E^+(v),\label{eq:potential-minimum}\\
E&=\max_{\sigma\in Q}\mathcal E^-(\sigma).\label{eq:flux-maximum}
\end{align}
\end{subequations}

\subsection{Network potentials and fluxes}
In coordinates $(y,t_e)$ aligned with member $e$, let $y\in\varepsilon S_e$ denote the position within its cross-section. The cross-sectional mean of the exact potential on $M_e$ is
\[
\overline u_e(t_e)=\frac{1}{|\Gamma_e|}\int_{\varepsilon S_e}u(y,t_e)\,dy .
\]
Let $\xi\in C_c^\infty(0,L_e)$. We define a test function $z_{e,\xi}$ on the whole network by
\[
z_{e,\xi}(x)=
\begin{cases}
\xi(t_e(x)) & \text{if }x\in M_e,\\
0 & \text{if }x\in\Omega_\varepsilon\setminus M_e .
\end{cases}
\]
On $M_e$, the value of $z_{e,\xi}$ is constant across each cross-section and varies with the axial coordinate $t_e$. Since $\xi$ has compact support in $(0,L_e)$, it vanishes in a neighborhood of each end of $M_e$. The two definitions of $z_{e,\xi}$ therefore agree across each interface. Thus $z_{e,\xi}\in H^1(\Omega_\varepsilon)$, and its trace on $\Gamma_D$ is zero. We may use $z_{e,\xi}$ in \eqref{eq:weak-problem}. Its gradient is $\xi'(t_e)\tau_e$ on $M_e$ and zero elsewhere. Since the cross-section is fixed along $M_e$, the weak derivative of $\overline u_e$ is the cross-sectional mean of $\partial_{t_e}u$. Hence
\[
0=\int_{\Omega_\varepsilon}\nabla u\cdot\nabla z_{e,\xi}\,dx
 =\int_{M_e}\partial_{t_e}u\,\xi'(t_e)\,dx
 =|\Gamma_e|\int_0^{L_e}\overline u_e'(t_e)\xi'(t_e)\,dt_e .
\]
This identity holds for every $\xi\in C_c^\infty(0,L_e)$. It follows that $\overline u_e''=0$ in the distributional sense. Thus the exact cross-sectional mean is affine in $t_e$, although the exact potential may vary within a cross-section. We use this property to choose a trial potential that is affine in $t_e$ and has one value on each cross-section. For the flux approximation, we choose a constant axial field on each $M_e$. These choices give the continuous network spaces
\begin{equation}\label{eq:network-spaces}
\begin{aligned}
V_{\mathrm{net}} &=\{v\in V_g\mid v|_{M_e}=\alpha_e+\beta_e t_e
                 \text{ for some }\alpha_e,\beta_e\in\R\text{ on every }M_e\},\\
Q_{\mathrm{net}} &=\{\sigma\in Q\mid \sigma|_{M_e}=s_e\tau_e
                 \text{ for some }s_e\in\R\text{ on every }M_e\}.
\end{aligned}
\end{equation}
On each member part $M_e$, a trial potential $v\in V_{\mathrm{net}}$ is affine in $t_e$ and constant across each cross-section. Since $v\in H^1(\Omega_\varepsilon)$, its patch and member traces agree on each interface $\Gamma_{j,r}$. We denote their common value by $\lambda_{j,r}$, which may differ from one interface to another. Let $\lambda_{e,1}$ and $\lambda_{e,2}$ be the values at $t_e=0$ and $t_e=L_e$, respectively. Each is either an interface value $\lambda_{j,r}$ or a prescribed Dirichlet value $g_i$. Thus the member slope is $\beta_e=(\lambda_{e,2}-\lambda_{e,1})/L_e$. A trial flux $\sigma\in Q_{\mathrm{net}}$ is chosen independently and has the form $\sigma=s_e\tau_e$ on $M_e$, where $s_e$ is the signed axial flux density and $q_e=|\Gamma_e|s_e$ is the signed total flux. Let $n_j$ be the outward unit normal to $\omega_j$. Since $\sigma\in H(\operatorname{div},\Omega_\varepsilon)$, the patch and member fluxes have the same normal component on $\Gamma_{j,r}$ when measured in the direction $n_j$, namely $(\sigma|_{\omega_j})\cdot n_j=s_e(\tau_e\cdot n_j)$. Since $\nabla v=\beta_e\tau_e$ on $M_e$ and $|M_e|=|\Gamma_e|L_e$, the member contributions are
\begin{equation}\label{eq:member-energies}
\int_{M_e}|\nabla v|^2\,dx=\frac{|\Gamma_e|}{L_e}(\lambda_{e,2}-\lambda_{e,1})^2,\qquad
\int_{M_e}|\sigma|^2\,dx=\frac{L_e}{|\Gamma_e|}q_e^2 .
\end{equation}

\subsection{Local patch problems and the global skeleton}
The Dirichlet values $g_i$ are given, while the interface potentials $\lambda_{j,r}$ are unknowns of the global potential problem. To compute the energy on one patch $\omega_j$, we fix a trial vector $\lambda_j=(\lambda_{j,1},\ldots,\lambda_{j,m_j})^\top$. A function in $H^1(\omega_j)$ with these traces is obtained by setting it to zero on $K_j$ and interpolating linearly along each arm to its interface value. The Poincar\'e inequality on the subspace of functions with zero interface traces gives coercivity, so the energy has a unique minimizer $w_{\lambda_j}$ with the specified traces. This minimizer is harmonic in $\omega_j$ and has zero normal derivative on $\partial\omega_j\cap\Gamma_N$. For $r=1,\ldots,m_j$, let $\phi_{j,r}$ be the minimizer with value one on $\Gamma_{j,r}$ and zero on the other interfaces. By linearity, $w_{\lambda_j}=\sum_{r=1}^{m_j}\lambda_{j,r}\phi_{j,r}$. Therefore,
\begin{equation}\label{eq:patch-potential}
\min_{\substack{w\in H^1(\omega_j)\\w|_{\Gamma_{j,r}}=\lambda_{j,r}\ \forall r}}
\norm{\nabla w}_{L^2(\omega_j)}^2
=\norm{\nabla w_{\lambda_j}}_{L^2(\omega_j)}^2
=\lambda_j^\top J_j^+\lambda_j,\qquad
(J_j^+)_{rs}=\int_{\omega_j}\nabla\phi_{j,r}\cdot\nabla\phi_{j,s}\,dx .
\end{equation}

Let $\sigma\in Q_{\mathrm{net}}$ and let $q_{j,r}$ denote its total outward flux through $\Gamma_{j,r}$. If $M_e$ is the adjoining member part, then $\sigma|_{M_e}=s_e\tau_e$ and $q_{j,r}=(\tau_e\cdot n_j)q_e$. Thus $(\sigma|_{\omega_j})\cdot n_j=q_{j,r}/|\Gamma_{j,r}|$ on $\Gamma_{j,r}$, while $(\sigma|_{\omega_j})\cdot n_j=0$ on $\partial\omega_j\cap\Gamma_N$. Integrating $\diver\sigma=0$ over $\omega_j$ gives
\begin{equation}\label{eq:patch-flux-balance}
0=\int_{\omega_j}\diver\sigma\,dx
 =\sum_{r=1}^{m_j}\int_{\Gamma_{j,r}}\sigma\cdot n_j\,ds
  +\int_{\partial\omega_j\cap\Gamma_N}\sigma\cdot n_j\,ds
 =\sum_{r=1}^{m_j}q_{j,r}.
\end{equation}
The signed member totals $q_e$ are unknowns of the global flux problem. For the local problem on $\omega_j$, we fix a trial vector $q_j=(q_{j,1},\ldots,q_{j,m_j})^\top$ satisfying \eqref{eq:patch-flux-balance}. A local flux $-\nabla p_j$ with the corresponding normal densities is obtained from the Neumann problem
\begin{equation}\label{eq:patch-flux-neumann}
\begin{aligned}
-\Delta p_j&=0 &&\text{in }\omega_j,\\
-\nabla p_j\cdot n_j&=\frac{q_{j,r}}{|\Gamma_{j,r}|} &&\text{on }\Gamma_{j,r},\quad r=1,\ldots,m_j,\\
-\nabla p_j\cdot n_j&=0 &&\text{on }\partial\omega_j\cap\Gamma_N .
\end{aligned}
\end{equation}
Its weak form is to find $p_j\in H^1(\omega_j)$ such that
\begin{equation}\label{eq:patch-flux-weak}
\int_{\omega_j}\nabla p_j\cdot\nabla z\,dx
=-\sum_{r=1}^{m_j}\frac{q_{j,r}}{|\Gamma_{j,r}|}\int_{\Gamma_{j,r}}z\,ds
\qquad\text{for every }z\in H^1(\omega_j).
\end{equation}
Taking $z=1$ gives precisely \eqref{eq:patch-flux-balance}, which is the compatibility condition for the prescribed Neumann data. Since \eqref{eq:patch-flux-weak} determines $p_j$ only up to an additive constant, we impose $\int_{\omega_j}p_j\,dx=0$. The trace inequality gives continuity of the right-hand side, and the Poincar\'e inequality gives coercivity on the zero-mean subspace of $H^1(\omega_j)$. The Lax--Milgram theorem therefore gives a unique solution on this subspace. Since both sides of \eqref{eq:patch-flux-weak} vanish on constants, the equation holds for every $z\in H^1(\omega_j)$.

Now we will see that $-\nabla p_j$ has the least energy among all divergence-free fluxes on $\omega_j$ whose outward normal component is $q_{j,r}/|\Gamma_{j,r}|$ on each interface $\Gamma_{j,r}$ and zero on $\partial\omega_j\cap\Gamma_N$. Let $\rho\in H(\operatorname{div},\omega_j)$ be any divergence-free field with the same normal component as $-\nabla p_j$ on $\partial\omega_j$. Then $\rho+\nabla p_j$ has zero divergence in $\omega_j$ and zero normal component on $\partial\omega_j$. Green's formula gives $\int_{\omega_j}(\rho+\nabla p_j)\cdot\nabla p_j\,dx=0$. Therefore,
\begin{equation}\label{eq:patch-flux-minimum}
\norm{\rho}_{L^2(\omega_j)}^2
=\norm{\nabla p_j}_{L^2(\omega_j)}^2+\norm{\rho+\nabla p_j}_{L^2(\omega_j)}^2 .
\end{equation}
For each balanced vector $a\in\R^{m_j}$, let $p_j(a)$ be the zero-mean solution of \eqref{eq:patch-flux-neumann} with total interface fluxes $a$. On the subspace of balanced vectors, define the symmetric operator $C_j$ by
\[
a^\top C_j b=\int_{\omega_j}\nabla p_j(a)\cdot\nabla p_j(b)\,dx
\qquad\text{for all balanced }a,b\in\R^{m_j}.
\]
For the balanced totals $q_j$, identity \eqref{eq:patch-flux-minimum} shows that $-\nabla p_j(q_j)$ is the unique flux of least energy with the normal components in \eqref{eq:patch-flux-neumann}. Its energy is
\begin{equation}\label{eq:patch-flux-energy}
q_j^\top C_jq_j=\norm{\nabla p_j(q_j)}_{L^2(\omega_j)}^2 .
\end{equation}

We now restrict the potential problem \eqref{eq:potential-minimum} and the flux problem \eqref{eq:flux-maximum} to the network spaces in \eqref{eq:network-spaces}. Their optimal values are
\[
E^+=\min_{v\in V_{\mathrm{net}}}\mathcal E^+(v),\qquad
E^-=\max_{\sigma\in Q_{\mathrm{net}}}\mathcal E^-(\sigma).
\]
Since $V_{\mathrm{net}}\subset V_g$ and $Q_{\mathrm{net}}\subset Q$, these values satisfy $E^-\leq E\leq E^+$.

For fixed interface values $\lambda=(\lambda_j)_j$, the values $\lambda_{j,r}$ and the Dirichlet data $g_i$ determine the affine potential on each $M_e$. On each patch, \eqref{eq:patch-potential} gives the minimizing potential $w_{\lambda_j}$. For fixed member totals $q=(q_e)_e$ satisfying \eqref{eq:patch-flux-balance}, the total outward flux through a Dirichlet face $\Gamma_i$ of member $e$ is $\Phi_i(q)=(\tau_e\cdot n)q_e$. Thus the boundary term in $\mathcal E^-$ is fixed. Maximizing $\mathcal E^-$ for this $q$ amounts to minimizing the squared flux norm on each patch, which gives the patch flux $-\nabla p_j(q_j)$ by \eqref{eq:patch-flux-minimum}.

At each interface $\Gamma_{j,r}$, the patch and member potentials have the same trace, and the patch and member fluxes have the same normal component in the direction $n_j$. Thus the local solutions assemble with the fields on the parts $M_e$ to give admissible network fields. Adding the member energies in \eqref{eq:member-energies} to the patch energies in \eqref{eq:patch-potential} and \eqref{eq:patch-flux-energy} gives the equivalent skeleton problems
\begin{subequations}\label{eq:reduced-energies}
\begin{align}
E^+&=\min_{\lambda\in\prod_j\R^{m_j}}
\left\{\sum_e\frac{|\Gamma_e|}{L_e}(\lambda_{e,2}-\lambda_{e,1})^2
+\sum_j\lambda_j^\top J_j^+\lambda_j\right\},\label{eq:skeleton-potential}\\
E^-&=\max_{\substack{q=(q_e)_e\\ \sum_{r=1}^{m_j}q_{j,r}=0\ \forall j}}
\left\{-2\sum_{i=1}^{N_D}g_i\Phi_i(q)
-\sum_e\frac{L_e}{|\Gamma_e|}q_e^2
-\sum_jq_j^\top C_jq_j\right\}.\label{eq:skeleton-flux}
\end{align}
\end{subequations}
For homogeneous Dirichlet data, zero potential energy forces the assembled potential to be constant on the connected network and hence zero. Thus the quadratic part of \eqref{eq:skeleton-potential} is positive definite in the free interface values, so the minimizer $\lambda$ is unique. In \eqref{eq:skeleton-flux}, the member term $\sum_e L_e q_e^2/|\Gamma_e|$ is positive for every nonzero $q$, and the patch energies are nonnegative. Hence the flux functional in \eqref{eq:skeleton-flux} is a strictly concave quadratic function on the balanced flux space and has a unique maximizer $q$. With $\lambda$ from \eqref{eq:skeleton-potential} and $q$ from \eqref{eq:skeleton-flux}, the corresponding potential and flux on each patch $\omega_j$ are $w_{\lambda_j}$ and $-\nabla p_j(q_j)$, respectively.

For the discrete problems, we assume that every patch $\omega_j$ is a polygon ($d=2$) or a polyhedron ($d=3$), that is, the cores $K_j$ are polytopes and, in three dimensions, the reference cross-sections $S_e$ are polygons. For each patch $\omega_j$, let $\mathcal T_{j,h}$ be a conforming mesh of simplices such that each interface $\Gamma_{j,r}$ is a union of boundary mesh faces. We denote the largest element diameter over all patch meshes by $h$. For a nonnegative integer $m$, let $\mathcal P_m(T)$ denote the polynomials of total degree at most $m$ on a simplex $T$. The Raviart--Thomas space of order $m$ on $T$ is $\mathrm{RT}_m(T)=[\mathcal P_m(T)]^d+x\mathcal P_m(T)$, where $x$ is the position vector.

For flux order $m$, the divergence-free Raviart--Thomas space on $\omega_j$ is
\begin{equation}\label{eq:discrete-patch-flux-space}
Q_{j,h}=\bigl\{\rho_h\in H(\operatorname{div},\omega_j)\mid
\rho_h|_T\in\mathrm{RT}_m(T),\quad \diver(\rho_h|_T)=0
\quad\text{for every }T\in\mathcal T_{j,h}\bigr\}.
\end{equation}
Membership in $H(\operatorname{div},\omega_j)$ ensures that the normal components agree across each interior mesh face when measured with the same normal. For potential degree $k\geq 1$ and flux order $m\geq 0$, we define the discrete network spaces by
\begin{equation}\label{eq:discrete-network-spaces}
\begin{aligned}
V_{\mathrm{net},h}
&=\bigl\{v_h\in V_{\mathrm{net}}\mid v_h|_T\in\mathcal P_k(T)
\text{ for every }T\in\mathcal T_{j,h}\text{ and every }j\bigr\},\\
Q_{\mathrm{net},h}
&=\bigl\{\sigma_h\in Q_{\mathrm{net}}\mid
\sigma_h|_{\omega_j}\in Q_{j,h}\text{ for every }j\bigr\}.
\end{aligned}
\end{equation}
Only the patches require a finite element mesh, since the two end values determine the affine potential on each $M_e$ and the total flux $q_e$ determines the constant axial field $(q_e/|\Gamma_e|)\tau_e$. By \eqref{eq:discrete-network-spaces}, $v_h=g$ on $\Gamma_D$ and $\sigma_h\cdot n=0$ on $\Gamma_N$. At each patch interface, the two traces of $v_h$ agree, as do the two normal components of $\sigma_h$ measured in the direction $n_j$. The discrete energy bounds are
\[
E_h^+=\min_{v_h\in V_{\mathrm{net},h}}\mathcal E^+(v_h),\qquad
E_h^-=\max_{\sigma_h\in Q_{\mathrm{net},h}}\mathcal E^-(\sigma_h).
\]
In the estimates below, $C$ denotes a positive constant whose dependence is stated with each estimate.

We recall the Raviart--Thomas approximation estimate of \cite[Prop. 5.1]{ErnGudiSmearsVohralik2022} for a field with zero normal trace on the whole patch boundary. For each simplex $T$, let $h_T=\diam(T)$. For an integer $\ell\geq0$, let $\Pi_{\ell,T}$ be the $L^2(T)$ projection onto $\mathcal P_\ell(T)$. Thus, for $f\in L^2(\omega_j)$, the polynomial $\Pi_{\ell,T}f$ is determined by
\[
\int_T (f-\Pi_{\ell,T}f)z\,dx=0
\qquad\text{for every }z\in\mathcal P_\ell(T).
\]

\begin{proposition}[See Prop. 5.1 in \cite{ErnGudiSmearsVohralik2022}]\label{prop:rt-patch-approximation}
Let $\mathcal T_{j,h}$ be a conforming simplicial mesh of the polygonal or polyhedral patch $\omega_j\subset\R^d$, $d\in\{2,3\}$, and suppose that the ratios of the element diameters to their inradii are bounded by a common constant. Let $p\geq1$ be an integer. Suppose that $\tau\in H(\operatorname{div},\omega_j)$ satisfies $\tau\cdot n_j=0$ on $\partial\omega_j$, and set $f=\diver\tau$. Then there exists $\tau_h\in H(\operatorname{div},\omega_j)$ with $\tau_h\cdot n_j=0$ on $\partial\omega_j$ such that
\[
\tau_h|_T\in\mathrm{RT}_p(T),\qquad
\diver(\tau_h|_T)=\Pi_{p,T}f
\qquad\text{for every }T\in\mathcal T_{j,h},
\]
and
\begin{equation}\label{eq:rt-patch-approximation}
\begin{aligned}
&\norm{\tau-\tau_h}_{L^2(\omega_j)}^2
+\sum_{T\in\mathcal T_{j,h}}\frac{h_T^2}{(p+1)^2}
 \norm{f-\Pi_{p,T}f}_{L^2(T)}^2\\
&\qquad\qquad\qquad\leq C\sum_{T\in\mathcal T_{j,h}}
\left(
\min_{\xi\in\mathrm{RT}_{p-1}(T)}\norm{\tau-\xi}_{L^2(T)}^2
+\frac{h_T^2}{p^2}\norm{f-\Pi_{p-1,T}f}_{L^2(T)}^2
\right).
\end{aligned}
\end{equation}
The constant $C$ depends only on the dimension and the mesh shape regularity bound.
\end{proposition}

\section{Energy bounds and approximation errors}\label{sec:energy-results}

\subsection{Two-sided energy bounds and local error indicators}\label{subsec:guaranteed-bounds}

The Prager--Synge identity \cite{PragerSynge1947} allows us to compute the sum of the squared errors in the potential gradient and the flux from the two network fields.

\begin{theorem}\label{thm:network-energy-bounds}
Let $u\in V_g$ solve \eqref{eq:weak-problem} with energy $E$. For every $v\in V_{\mathrm{net}}$ and $\sigma\in Q_{\mathrm{net}}$, the energy bounds satisfy
\begin{equation}\label{eq:network-energy-enclosure}
\mathcal E^-(\sigma)\leq E^-\leq E\leq E^+\leq\mathcal E^+(v),
\end{equation}
and
\begin{equation}\label{eq:network-energy-error}
\begin{aligned}
\mathcal E^+(v)-\mathcal E^-(\sigma)
 &=\norm{\nabla(v-u)}_{L^2(\Omega_\varepsilon)}^2+\norm{\sigma+\nabla u}_{L^2(\Omega_\varepsilon)}^2 =\norm{\sigma+\nabla v}_{L^2(\Omega_\varepsilon)}^2 .
\end{aligned}
\end{equation}
\end{theorem}

\begin{proof}
Since $v\in V_{\mathrm{net}}$ and $u\in V_g$ have the same trace on $\Gamma_D$, their difference $v-u$ belongs to $V_0$. Testing \eqref{eq:weak-problem} with $v-u$ gives $\int_{\Omega_\varepsilon}\nabla u\cdot\nabla(v-u)\,dx=0$ and therefore we have
\begin{equation}\label{eq:network-potential-excess}
\begin{aligned}
\mathcal E^+(v)-E
 &=\int_{\Omega_\varepsilon}\bigl(|\nabla v|^2-|\nabla u|^2\bigr)\,dx\\
 &=\norm{\nabla(v-u)}_{L^2(\Omega_\varepsilon)}^2
   +2\int_{\Omega_\varepsilon}\nabla u\cdot\nabla(v-u)\,dx =\norm{\nabla(v-u)}_{L^2(\Omega_\varepsilon)}^2 .
\end{aligned}
\end{equation}
Now let us take $w=u$ in \eqref{eq:boundary-functional}, which gives $\sum_{i=1}^{N_D}g_i\Phi_i=\int_{\Omega_\varepsilon}\sigma\cdot\nabla u\,dx$. Therefore, \eqref{eq:exact-energy} and \eqref{eq:energy-functionals} give
\begin{equation}\label{eq:network-flux-deficit}
\begin{aligned}
E-\mathcal E^-(\sigma)
 &=\norm{\nabla u}_{L^2(\Omega_\varepsilon)}^2+2\sum_{i=1}^{N_D}g_i\Phi_i+\norm{\sigma}_{L^2(\Omega_\varepsilon)}^2\\
 &=\int_{\Omega_\varepsilon}\bigl(|\nabla u|^2+2\sigma\cdot\nabla u+|\sigma|^2\bigr)\,dx =\norm{\sigma+\nabla u}_{L^2(\Omega_\varepsilon)}^2 .
\end{aligned}
\end{equation}
Adding \eqref{eq:network-potential-excess} and \eqref{eq:network-flux-deficit} gives the first equality in \eqref{eq:network-energy-error}. Both squared errors are nonnegative. Thus every lower trial energy is at most $E$, and every upper trial energy is at least $E$. Maximizing the lower trial energy over $Q_{\mathrm{net}}$ and minimizing the upper trial energy over $V_{\mathrm{net}}$ gives \eqref{eq:network-energy-enclosure}.

Equation \eqref{eq:boundary-functional} with $w=v$ gives $\sum_{i=1}^{N_D}g_i\Phi_i=\int_{\Omega_\varepsilon}\sigma\cdot\nabla v\,dx$. Substitution in \eqref{eq:energy-functionals} gives the second equality in \eqref{eq:network-energy-error}.
\end{proof}

Since $V_{\mathrm{net},h}\subset V_{\mathrm{net}}$ and $Q_{\mathrm{net},h}\subset Q_{\mathrm{net}}$, identity \eqref{eq:network-energy-error} holds for every $v_h\in V_{\mathrm{net},h}$ and $\sigma_h\in Q_{\mathrm{net},h}$. The definitions of the discrete minimum and maximum give
\begin{equation}\label{eq:network-discrete-enclosure}
\mathcal E^-(\sigma_h)\leq E_h^-\leq E^-\leq E\leq E^+\leq E_h^+\leq\mathcal E^+(v_h).
\end{equation}

For any $v\in V_{\mathrm{net}}$ and $\sigma\in Q_{\mathrm{net}}$, the integral of $|\sigma+\nabla v|^2$ splits over the patches $\omega_j$ and the remaining member parts $M_e$. Thus \eqref{eq:network-energy-error} gives
\begin{equation}\label{eq:network-local-contributions}
\mathcal E^+(v)-\mathcal E^-(\sigma)=\sum_j\eta_{\omega_j}^2+\sum_e\eta_{M_e}^2,
\end{equation}
where $\eta_{\omega_j}^2=\norm{\sigma+\nabla v}_{L^2(\omega_j)}^2$ and $\eta_{M_e}^2=\norm{\sigma+\nabla v}_{L^2(M_e)}^2$. On $M_e$, the network fields satisfy $\nabla v=\beta_e\tau_e$ and $\sigma=s_e\tau_e$. Since $|\tau_e|=1$ and $|M_e|=|\Gamma_e|L_e$, the member contribution can be evaluated directly as \(
\eta_{M_e}^2=|\Gamma_e|L_e(s_e+\beta_e)^2\). At a minimizing potential and a maximizing flux, the sum in \eqref{eq:network-local-contributions} is $E^+-E^-$ in the continuous spaces and $E_h^+-E_h^-$ in the discrete spaces. 

\subsection{Efficiency of the continuous energy bounds}\label{subsec:continuous-efficiency}

We now compare the width $E^+-E^-$ of the energy interval in Theorem \ref{thm:network-energy-bounds} with the best squared gradient error in $V_{\mathrm{net}}$.

\begin{theorem}\label{thm:continuous-efficiency}
Suppose that \textup{(A1)}--\textup{(A3)} hold. Let $u\in V_g$ solve \eqref{eq:weak-problem}, and let $v\in V_{\mathrm{net}}$ be the network potential attaining $E^+$. Then
\begin{equation}\label{eq:continuous-efficiency}
E^+-E^-\leq C\norm{\nabla(u-v)}_{L^2(\Omega_\varepsilon)}^2
=C\min_{w\in V_{\mathrm{net}}}\norm{\nabla(u-w)}_{L^2(\Omega_\varepsilon)}^2,
\end{equation}
where $C$ depends only on $a_0$ and the reference cross-sections in \textup{(A1)}. Since $E^+-E$ equals the squared error $\norm{\nabla(u-v)}_{L^2(\Omega_\varepsilon)}^2$ by \eqref{eq:network-energy-error}, the width of the energy interval and the best squared gradient error are equivalent,
\[
E^+-E\leq E^+-E^-\leq C\,(E^+-E).
\]
\end{theorem}

\begin{proof}
Since $\mathcal E^+(v)=E^+$ and $\mathcal E^-(\sigma)\leq E^-$ for every $\sigma\in Q_{\mathrm{net}}$, identity \eqref{eq:network-energy-error} gives
\begin{equation}\label{eq:continuous-gap-comparison}
E^+-E^-\leq\mathcal E^+(v)-\mathcal E^-(\sigma)
=\norm{\sigma+\nabla v}_{L^2(\Omega_\varepsilon)}^2 .
\end{equation}
We will construct a flux $\sigma\in Q_{\mathrm{net}}$ for which the right-hand side of \eqref{eq:continuous-gap-comparison} is bounded by $C$ times the squared error $\norm{\nabla(u-v)}_{L^2(\Omega_\varepsilon)}^2$.

We first choose the flux on the member parts. Since $\nabla v=\beta_e\tau_e$ on $M_e$, we set $\sigma|_{M_e}=-\beta_e\tau_e$. Its total flux through a cross-section in the direction $\tau_e$ is $q_e=-|\Gamma_e|\beta_e$. If $M_e$ meets $\omega_j$ at $t_e=0$, then $n_j=\tau_e$ there and the total outward flux from the patch is $q_{j,r}=q_e$. If $M_e$ meets $\omega_j$ at $t_e=L_e$, then $n_j=-\tau_e$ there and $q_{j,r}=-q_e$.

Before solving the Neumann problem \eqref{eq:patch-flux-neumann} on $\omega_j$, we must show that the outward totals \(q_{j,r}\) on its interfaces sum to zero. We use the fact that $v$ minimizes the potential energy on the whole network. Let $w\in H^1(\omega_j)$ have the constant value $c_r$ on $\Gamma_{j,r}$ for each $r=1,\ldots,m_j$. We extend $w$ to a function $Z$ by setting $Z=w$ on $\omega_j$ and $Z=0$ on the other patches and on the Dirichlet faces. On each $M_e$, we interpolate affinely between these end values. Thus $Z$ has zero Dirichlet trace, and $v+sZ$ is an admissible network potential for every $s\in\R$.

Since $v$ attains the minimum, $\mathcal E^+(v+sZ)\geq\mathcal E^+(v)$. Expanding the difference gives
\[
0\leq\mathcal E^+(v+sZ)-\mathcal E^+(v)
=2s\int_{\Omega_\varepsilon}\nabla v\cdot\nabla Z\,dx
+s^2\norm{\nabla Z}_{L^2(\Omega_\varepsilon)}^2 .
\]
This inequality holds for both positive and negative $s$ arbitrarily close to zero. Hence the coefficient of $s$ must vanish, which gives $\int_{\Omega_\varepsilon}\nabla v\cdot\nabla Z\,dx=0$. Let us write this integral in terms of $w$ and its interface values. The patch contribution is $\int_{\omega_j}\nabla v\cdot\nabla w\,dx$, since $Z=0$ on the other patches. If $Z_e(0)$ and $Z_e(L_e)$ denote the two end values on $M_e$, its contribution is
\[
\int_{M_e}\nabla v\cdot\nabla Z\,dx
=|\Gamma_e|\beta_e\bigl(Z_e(L_e)-Z_e(0)\bigr)
=q_e Z_e(0)-q_e Z_e(L_e).
\]
At an end belonging to $\omega_j$, the corresponding term is $q_{j,r}c_r$ with the outward sign determined above. All other end values are zero. Summing the patch and member contributions therefore gives
\begin{equation}\label{eq:continuous-patch-variation}
0=\int_{\Omega_\varepsilon}\nabla v\cdot\nabla Z\,dx
=\int_{\omega_j}\nabla v\cdot\nabla w\,dx+\sum_{r=1}^{m_j}q_{j,r}c_r .
\end{equation}
We now choose $w=1$ on $\omega_j$. Then $\nabla w=0$ and $c_r=1$ on every interface. Thus \eqref{eq:continuous-patch-variation} gives $\sum_{r=1}^{m_j}q_{j,r}=0$. We can now define $\sigma$ inside each patch. On $\Gamma_{j,r}$ we prescribe the outward flux density $q_{j,r}/|\Gamma_{j,r}|$, and on $\partial\omega_j\cap\Gamma_N$ we prescribe zero flux. The balance just proved is the compatibility condition for these data. Let $p_j$ be the unique zero-mean solution of \eqref{eq:patch-flux-weak} with these prescribed values. Our flux on the whole network is
\[
\sigma|_{M_e}=-\beta_e\tau_e,\qquad
\sigma|_{\omega_j}=-\nabla p_j .
\]
Since $p_j$ is harmonic in $\omega_j$ and $-\beta_e\tau_e$ is constant on $M_e$, we have $\diver\sigma=0$ in each patch and each member part. On $\Gamma_{j,r}$, \eqref{eq:patch-flux-neumann} gives
\[
(\sigma|_{\omega_j})\cdot n_j
=-\nabla p_j\cdot n_j
=\frac{q_{j,r}}{|\Gamma_{j,r}|}
=-\beta_e\tau_e\cdot n_j
=(\sigma|_{M_e})\cdot n_j .
\]
Thus $\sigma\in H(\operatorname{div},\Omega_\varepsilon)$. On $\partial\omega_j\cap\Gamma_N$, we have $-\nabla p_j\cdot n_j=0$ by \eqref{eq:patch-flux-neumann}. On $\partial M_e\cap\Gamma_N$, we have $\tau_e\cdot n=0$. Hence $\sigma\cdot n=0$ on $\Gamma_N$, and $\sigma\in Q_{\mathrm{net}}$.

It remains to estimate $\sigma+\nabla v$. This field vanishes on each $M_e$. On $\omega_j$, it equals $\nabla z_j$, where 
\begin{equation}\label{eq:error_z}
z_j=v|_{\omega_j}-p_j.
\end{equation}
To estimate $\nabla z_j$, we first take any $w\in H^1(\omega_j)$ with constant interface values $c_r$. Equation \eqref{eq:patch-flux-weak} gives $\int_{\omega_j}\nabla p_j\cdot\nabla w\,dx=-\sum_r q_{j,r}c_r$. By \eqref{eq:continuous-patch-variation}, the same equality holds with $v$ in place of $p_j$. Subtracting gives
\begin{equation}\label{eq:continuous-patch-orthogonality}
\int_{\omega_j}\nabla z_j\cdot\nabla w\,dx=0
\qquad\text{for every $w\in H^1(\omega_j)$ with constant trace on each interface.}
\end{equation}

We next use \eqref{eq:continuous-patch-orthogonality} to express the patch error in terms of a function supported near the interfaces. Let $\delta=\min\{1,a_0\}\varepsilon$. At each $\Gamma_{j,r}$, let $A_{j,r}$ be the strip of length $\delta$ extending from the interface into the arm. This strip fits inside the arm by \textup{(A2)}. We measure $t$ from the interface into the arm and denote the mean of $z_j$ on the interface by \( \overline z_{j,r}=\frac{1}{|\Gamma_{j,r}|}\int_{\Gamma_{j,r}}z_j\,ds\).
On each strip $A_{j,r}$ we set
\[
\psi_j(y,t)=\left(1-\frac{t}{\delta}\right)\bigl(z_j(y,t)-\overline z_{j,r}\bigr),
\]
and we set $\psi_j=0$ on the rest of $\omega_j$. Since the cutoff vanishes at $t=\delta$, we have $\psi_j\in H^1(\omega_j)$. At $t=0$, the trace of $\psi_j$ is $z_j-\overline z_{j,r}$. Thus $z_j-\psi_j$ is constant on each interface, while $\psi_j$ has mean zero there. The first property allows us to take $w=z_j-\psi_j$ in \eqref{eq:continuous-patch-orthogonality}. The second gives $\int_{\omega_j}\nabla p_j\cdot\nabla\psi_j\,dx=0$ by \eqref{eq:patch-flux-weak}. We obtain
\begin{equation}\label{eq:continuous-patch-test}
\norm{\nabla z_j}_{L^2(\omega_j)}^2
=\int_{\omega_j}\nabla z_j\cdot\nabla\psi_j\,dx
=\int_{\omega_j}\nabla v\cdot\nabla\psi_j\,dx .
\end{equation}

We need a bound for $\nabla\psi_j$ that is uniform in the network width. Scaling $A_{j,r}$ by $1/\varepsilon$ gives the reference strip $S_e\times(0,\min\{1,a_0\})$. On this strip, the Poincar\'e inequality for functions with zero mean on the interface face follows from the usual Poincar\'e and trace inequalities. By \textup{(A1)}, there are only finitely many reference strips. Since $z_j-\overline z_{j,r}$ has zero mean on $\Gamma_{j,r}$, scaling back gives
\[
\norm{z_j-\overline z_{j,r}}_{L^2(A_{j,r})}
\leq C\varepsilon\norm{\nabla z_j}_{L^2(A_{j,r})}.
\]
The derivative of the cutoff has magnitude $1/\delta$. Thus
\[
\norm{\nabla\psi_j}_{L^2(A_{j,r})}
\leq \norm{\nabla z_j}_{L^2(A_{j,r})}
+\delta^{-1}\norm{z_j-\overline z_{j,r}}_{L^2(A_{j,r})}
\leq C\norm{\nabla z_j}_{L^2(A_{j,r})},
\]
where we used $\varepsilon/\delta=1/\min\{1,a_0\}$. The constant depends only on $a_0$ and the reference cross-sections. To bring the exact solution $u$ into \eqref{eq:continuous-patch-test}, we extend the functions $\psi_j$ to a single test function $\Psi$ on $\Omega_\varepsilon$. On each patch we set $\Psi=\psi_j$. Across each interface, we reflect $\psi_j$ into a strip of length $\delta$ in the adjoining $M_e$, and we set $\Psi=0$ on the rest of $M_e$. These strips have disjoint interiors by \textup{(A3)}. The traces agree at each interface, and the reflected functions vanish at the far ends of their strips. Hence $\Psi\in V_0$. Reflection preserves the gradient norm, so the strip estimate gives
\[
\norm{\nabla\Psi}_{L^2(\Omega_\varepsilon)}^2
=2\sum_j\norm{\nabla\psi_j}_{L^2(\omega_j)}^2
\leq C\sum_j\norm{\nabla z_j}_{L^2(\omega_j)}^2
=C\norm{\sigma+\nabla v}_{L^2(\Omega_\varepsilon)}^2,
\]
where the last equality follows from \eqref{eq:error_z}, since $\sigma+\nabla v=\nabla z_j$ on $\omega_j$ and $\sigma+\nabla v=0$ on each $M_e$. The integral of $\Psi$ over each end face of $M_e$ is zero. On a patch interface, the trace of $\Psi$ equals that of $\psi_j$, which has mean zero there. On a Dirichlet face, the trace of $\Psi$ is zero. Since $\nabla v=\beta_e\tau_e$ on $M_e$, integration along the member gives
\[
\int_{M_e}\nabla v\cdot\nabla\Psi\,dx
=\beta_e\int_{\varepsilon S_e}\bigl(\Psi(y,L_e)-\Psi(y,0)\bigr)\,dy=0 .
\]
We may therefore sum \eqref{eq:continuous-patch-test} over the patches and write the resulting integral over the whole network. Also, $\Psi\in V_0$ gives $\int_{\Omega_\varepsilon}\nabla u\cdot\nabla\Psi\,dx=0$ by \eqref{eq:weak-problem}. It follows that
\[
\begin{aligned}
\norm{\sigma+\nabla v}_{L^2(\Omega_\varepsilon)}^2
&=\sum_j\norm{\nabla z_j}_{L^2(\omega_j)}^2
=\int_{\Omega_\varepsilon}\nabla(v-u)\cdot\nabla\Psi\,dx\\
&\leq C\norm{\nabla(u-v)}_{L^2(\Omega_\varepsilon)}
       \norm{\sigma+\nabla v}_{L^2(\Omega_\varepsilon)} .
\end{aligned}
\]
This estimate and \eqref{eq:continuous-gap-comparison} give $E^+-E^-\leq C\norm{\nabla(u-v)}_{L^2(\Omega_\varepsilon)}^2$. Finally, \eqref{eq:network-potential-excess} gives $\mathcal E^+(w)-E=\norm{\nabla(u-w)}_{L^2(\Omega_\varepsilon)}^2$ for every $w\in V_{\mathrm{net}}$. Since $v$ minimizes $\mathcal E^+$, it also minimizes the squared gradient error. This proves \eqref{eq:continuous-efficiency}.
\end{proof}

\subsection{Efficiency of the discrete energy bounds}\label{subsec:discrete-efficiency}

We now consider the energy bounds obtained when the patch problems are solved by finite elements. We compare the width $E_h^+-E_h^-$ of the resulting interval with the best squared gradient error in $V_{\mathrm{net},h}$.

\begin{theorem}\label{thm:discrete-efficiency}
Suppose that \textup{(A1)}--\textup{(A3)} hold and let $u\in V_g$ solve \eqref{eq:weak-problem}. Assume that the patch meshes have a common shape regularity bound and that the degrees in \eqref{eq:discrete-network-spaces} satisfy $m\geq k\geq 1$. If $v_h\in V_{\mathrm{net},h}$ attains $E_h^+$, then
\begin{equation}\label{eq:discrete-efficiency}
E_h^+-E_h^-
\leq C\norm{\nabla(u-v_h)}_{L^2(\Omega_\varepsilon)}^2
= C\min_{w_h\in V_{\mathrm{net},h}}\norm{\nabla(u-w_h)}_{L^2(\Omega_\varepsilon)}^2 .
\end{equation}
The constant $C$ depends only on $a_0$, the reference cross-sections in \textup{(A1)}, the dimension, and the shape regularity bound.
\end{theorem}

\begin{proof}
Since $v_h$ attains $E_h^+$ and $E_h^-$ is the maximum of $\mathcal E^-$ over $Q_{\mathrm{net},h}$, the energy identity \eqref{eq:network-energy-error} gives
\begin{equation}\label{eq:discrete-trial-gap}
E_h^+-E_h^-\leq \mathcal E^+(v_h)-\mathcal E^-(\sigma_h)
=\norm{\sigma_h+\nabla v_h}_{L^2(\Omega_\varepsilon)}^2
\qquad\text{for every }\sigma_h\in Q_{\mathrm{net},h}.
\end{equation}
It therefore suffices to construct one discrete flux $\sigma_h$ for which the right-hand side of \eqref{eq:discrete-trial-gap} is bounded by $C\norm{\nabla(u-v_h)}_{L^2(\Omega_\varepsilon)}^2$. We first obtain the corresponding bound for the continuous network flux $\sigma\in Q_{\mathrm{net}}$ attaining $E^-$. Since $\mathcal E^-(\sigma)=E^-$, applying \eqref{eq:network-energy-error} to $v_h$ and $\sigma$ gives
\[
\norm{\sigma+\nabla v_h}_{L^2(\Omega_\varepsilon)}^2
=E_h^+-E^-=(E_h^+-E)+(E-E^-).
\]
By \eqref{eq:network-potential-excess}, $E_h^+-E= \norm{\nabla(u-v_h)}_{L^2(\Omega_\varepsilon)}^2$. To bound \(E-E^-\), we use $E\leq E^+$ and apply \eqref{eq:continuous-efficiency}. Since $v_h\in V_{\mathrm{net},h}\subset V_{\mathrm{net}}$, we obtain
\[
E-E^-\leq E^+-E^-
\leq C\min_{w\in V_{\mathrm{net}}}\norm{\nabla(u-w)}_{L^2(\Omega_\varepsilon)}^2
\leq C\norm{\nabla(u-v_h)}_{L^2(\Omega_\varepsilon)}^2.
\]
Combining these bounds, we therefore have
\begin{equation}\label{eq:discrete-comparison-flux}
\norm{\sigma+\nabla v_h}_{L^2(\Omega_\varepsilon)}^2
\leq C\norm{\nabla(u-v_h)}_{L^2(\Omega_\varepsilon)}^2 .
\end{equation}
We now construct $\sigma_h\in Q_{\mathrm{net},h}$ to approximate the flux $\sigma\in Q_{\mathrm{net}}$ in \eqref{eq:discrete-comparison-flux}. Since $\sigma|_{M_e}=s_e\tau_e$ already has the required form on each $M_e$, we set $\sigma_h|_{M_e}=\sigma|_{M_e}$. It remains to construct $\sigma_h|_{\omega_j}\in Q_{j,h}$ on each patch $\omega_j$ with the normal trace
\begin{equation}\label{eq:discrete-patch-normal}
\sigma_h\cdot n_j=\sigma\cdot n_j=
\begin{cases}
q_{j,r}/|\Gamma_{j,r}| & \text{on }\Gamma_{j,r},\quad r=1,\ldots,m_j,\\
0 & \text{on }\partial\omega_j\cap\Gamma_N,
\end{cases}
\end{equation}
where $q_{j,r}$ is the total outward flux of $\sigma$ through $\Gamma_{j,r}$.

To apply the Raviart--Thomas approximation estimate with zero normal component on $\partial\omega_j$, we first represent the boundary values in \eqref{eq:discrete-patch-normal} by a field $b_h$. For each $T\in\mathcal T_{j,h}$ with outward unit normal $n_T$, we define $b_h|_T\in\mathrm{RT}_0(T)$ by its flux integrals on the faces $F$ of $T$,
\[
\int_F (b_h|_T)\cdot n_T\,ds=
\begin{cases}
\displaystyle |F|\,\frac{q_{j,r}}{|\Gamma_{j,r}|} & \text{if }F\subset\Gamma_{j,r},\\[4pt]
0 & \text{if }F\text{ is an interior mesh face or }F\subset\partial\omega_j\cap\Gamma_N .
\end{cases}
\]
The prescribed face integrals determine $b_h|_T$ uniquely. Since $b_h|_T\in\mathrm{RT}_0(T)$, its normal component on each face $F$ is constant and therefore equals its face average,
\[
\left.(b_h|_T)\cdot n_T\right|_F =\frac{1}{|F|}\int_F (b_h|_T)\cdot n_T\,ds .
\]
If two simplices $T_1$ and $T_2$ share a face $F$, the prescribed flux integral on $F$ is zero for each simplex. The face-average identity gives $(b_h|_{T_1})\cdot n_{T_1}=0$ and $(b_h|_{T_2})\cdot n_{T_2}=0$ on $F$. Thus the normal component has zero jump across every interior face, and $b_h\in H(\operatorname{div},\omega_j)$. If a face $F$ of $T$ lies on $\partial\omega_j$, then $n_T=n_j$ on $F$. Dividing the prescribed flux integral by $|F|$ gives $b_h\cdot n_j=q_{j,r}/|\Gamma_{j,r}|$ on each $F\subset\Gamma_{j,r}$ and $b_h\cdot n_j=0$ on each $F\subset\partial\omega_j\cap\Gamma_N$. Hence \eqref{eq:discrete-patch-normal} gives $(\sigma|_{\omega_j}-b_h)\cdot n_j=0$ on $\partial\omega_j$.

We apply Proposition \ref{prop:rt-patch-approximation} with $p=k$ and $\tau=\sigma|_{\omega_j}-b_h$. Let $f=\diver\tau$. Since $\diver\sigma=0$ and $b_h|_T\in\mathrm{RT}_0(T)$, we have $f|_T=-\diver(b_h|_T)\in\mathcal P_0(T)$ on every simplex $T$. Since $k\geq1$, the constant $f|_T$ belongs to both $\mathcal P_{k-1}(T)$ and $\mathcal P_k(T)$. Therefore,
\[
\Pi_{k-1,T}f=\Pi_{k,T}f=f|_T,\qquad
\norm{f-\Pi_{k-1,T}f}_{L^2(T)}
=\norm{f-\Pi_{k,T}f}_{L^2(T)}=0 .
\]
Let $\tau_h$ be the field given by Proposition \ref{prop:rt-patch-approximation}. We set $\sigma_h|_{\omega_j}=b_h+\tau_h$. The divergence and boundary conditions in the proposition give
\[
\begin{aligned}
\diver(\sigma_h|_T)
&=\diver(b_h|_T)+\Pi_{k,T}f=0
&&\text{for every }T\in\mathcal T_{j,h},\\
\sigma_h\cdot n_j
&=b_h\cdot n_j+\tau_h\cdot n_j=\sigma\cdot n_j
&&\text{on }\partial\omega_j .
\end{aligned}
\]
On each $T\in\mathcal T_{j,h}$, we have $b_h|_T\in\mathrm{RT}_0(T)$ and $\tau_h|_T\in\mathrm{RT}_k(T)$. Hence $(b_h+\tau_h)|_T\in\mathrm{RT}_k(T)\subset\mathrm{RT}_m(T)$. Together with the divergence and normal trace identities above, this gives $\sigma_h|_{\omega_j}\in Q_{j,h}$ with the boundary values in \eqref{eq:discrete-patch-normal}. Subtracting $\sigma_h|_{\omega_j}=b_h+\tau_h$ from $\sigma|_{\omega_j}=b_h+\tau$ gives $(\sigma-\sigma_h)|_{\omega_j}=\tau-\tau_h$. Since $b_h|_T\in\mathrm{RT}_{k-1}(T)$, the fields $b_h|_T+\xi$ range over $\mathrm{RT}_{k-1}(T)$ as $\xi$ ranges over the same space. Thus \eqref{eq:rt-patch-approximation} gives
\begin{equation}\label{eq:discrete-rt-approximation}
\begin{aligned}
\norm{\sigma-\sigma_h}_{L^2(\omega_j)}^2\leq C\sum_{T\in\mathcal T_{j,h}}
\min_{\xi\in\mathrm{RT}_{k-1}(T)}\norm{\sigma-b_h-\xi}_{L^2(T)}^2=C\sum_{T\in\mathcal T_{j,h}}
\min_{\xi\in\mathrm{RT}_{k-1}(T)}\norm{\sigma-\xi}_{L^2(T)}^2 ,
\end{aligned}
\end{equation}
where $C$ depends only on the dimension and the shape regularity bound. Since $v_h|_T\in\mathcal P_k(T)$, we have $-\nabla(v_h|_T)\in[\mathcal P_{k-1}(T)]^d\subset\mathrm{RT}_{k-1}(T)$. Thus, on each $T$, the minimum in the last sum of \eqref{eq:discrete-rt-approximation} is at most $\norm{\sigma+\nabla v_h}_{L^2(T)}^2$. Summing over $T\in\mathcal T_{j,h}$ gives
\begin{equation}\label{eq:discrete-patch-flux-error}
\norm{\sigma_h-\sigma}_{L^2(\omega_j)}^2
\leq C\norm{\sigma+\nabla v_h}_{L^2(\omega_j)}^2 .
\end{equation}
Let $\Gamma_{j,r}$ be an interface between $\omega_j$ and $M_e$. By \eqref{eq:discrete-patch-normal} and the definition of $q_{j,r}$, we have
\[
(\sigma_h|_{\omega_j})\cdot n_j
=\frac{q_{j,r}}{|\Gamma_{j,r}|}
=(s_e\tau_e)\cdot n_j
=(\sigma_h|_{M_e})\cdot n_j
\qquad\text{on }\Gamma_{j,r}.
\]
Moreover, $(\sigma_h|_{\omega_j})\cdot n_j=0$ on $\partial\omega_j\cap\Gamma_N$, and $s_e\tau_e$ is tangent to $\partial M_e\cap\Gamma_N$. Since $\sigma_h|_{\omega_j}\in Q_{j,h}$ on every patch and $\sigma_h|_{M_e}=s_e\tau_e$ on every member part, it follows from \eqref{eq:discrete-network-spaces} that $\sigma_h\in Q_{\mathrm{net},h}$. Since $(\sigma_h-\sigma)|_{M_e}=0$ for every $e$, we obtain from \eqref{eq:discrete-patch-flux-error}
\[
\begin{aligned}
\norm{\sigma_h-\sigma}_{L^2(\Omega_\varepsilon)}^2=\sum_j\norm{\sigma_h-\sigma}_{L^2(\omega_j)}^2 \leq C\sum_j\norm{\sigma+\nabla v_h}_{L^2(\omega_j)}^2
\leq C\norm{\sigma+\nabla v_h}_{L^2(\Omega_\varepsilon)}^2 .
\end{aligned}
\]
We now use the constructed flux $\sigma_h$ in \eqref{eq:discrete-trial-gap}. Writing $\sigma_h+\nabla v_h=(\sigma_h-\sigma)+(\sigma+\nabla v_h)$ and using the bound for $\sigma_h-\sigma$, we obtain
\[
\begin{aligned}
E_h^+-E_h^- \leq \norm{\sigma_h+\nabla v_h}_{L^2(\Omega_\varepsilon)}^2\leq 2\norm{\sigma_h-\sigma}_{L^2(\Omega_\varepsilon)}^2
     +2\norm{\sigma+\nabla v_h}_{L^2(\Omega_\varepsilon)}^2
 \leq C\norm{\sigma+\nabla v_h}_{L^2(\Omega_\varepsilon)}^2 .
\end{aligned}
\]
Estimate \eqref{eq:discrete-comparison-flux} gives the required bound in terms of $\norm{\nabla(u-v_h)}_{L^2(\Omega_\varepsilon)}^2$. Finally, \eqref{eq:network-potential-excess} holds for every $w_h\in V_{\mathrm{net},h}$. Since $v_h$ minimizes $\mathcal E^+$ over $V_{\mathrm{net},h}$, it also minimizes the squared gradient error over the same space. This proves \eqref{eq:discrete-efficiency}.
\end{proof}

\subsection{Exponential decay of the energy gap with arm length}\label{subsec:arm-length}

For a fixed domain $\Omega_\varepsilon$, increasing the arm lengths shortens the parts $M_e$ on which the potential must be affine and the flux must be constant. Thus the spaces in \eqref{eq:network-spaces} enlarge, so $E^+$ can only decrease and $E^-$ can only increase. We now estimate the width $E^+-E^-$ in terms of the shortest arm length.

\begin{theorem}\label{thm:arm-length}
Suppose that \textup{(A1)}--\textup{(A3)} hold and that the network contains at least one junction patch. Let $a_{\min}=\min_j a_j$ and let $\mu>0$ be such that $\mu^2$ is the smallest of the first positive Neumann eigenvalues of the reference cross-sections $S_e$. Then the continuous energy bounds satisfy
\begin{equation}\label{eq:arm-length-gap}
E^+-E^-\leq C\exp\!\left(-\frac{2\mu a_{\min}}{\varepsilon}\right)E,
\end{equation}
where $C$ depends only on $a_0$ and the reference cross-sections in \textup{(A1)}. In two dimensions, $\mu=\pi$.
\end{theorem}

\begin{proof}
By \eqref{eq:continuous-efficiency}, it suffices to construct $v\in V_{\mathrm{net}}$ and then estimate $\norm{\nabla(u-v)}_{L^2(\Omega_\varepsilon)}^2$. Fix a member $e$ and choose a core $K_j$ at one of its ends. Let $t$ denote the axial distance from the face where the member meets $K_j$. In these coordinates the whole member is $D_e=\varepsilon S_e\times(0,\ell_e)$, and the arm adjoining $K_j$ occupies $0<t<a_j$. The first patch interface is therefore at $t=a_j$. If the other end meets a core $K_k$, then $M_e=\varepsilon S_e\times(a_j,\ell_e-a_k)$. If the other end is a Dirichlet face, then $M_e=\varepsilon S_e\times(a_j,\ell_e)$. To estimate the variation of $u$ from its cross-sectional mean, we define both quantities on the whole member by
\[
\overline u_e(t)=\frac{1}{|\Gamma_e|}\int_{\varepsilon S_e}u(y,t)\,dy,
\qquad z_e(y,t)=u(y,t)-\overline u_e(t).
\]
Let $\xi\in C_c^\infty(0,\ell_e)$. The function equal to $\xi(t)$ on $D_e$ and zero elsewhere belongs to $V_0$. Testing \eqref{eq:weak-problem} with this function gives
\[
0=\int_{D_e}\partial_t u(y,t)\,\xi'(t)\,dx
  =|\Gamma_e|\int_0^{\ell_e}\overline u_e'(t)\,\xi'(t)\,dt .
\]
Hence $\overline u_e''=0$ in $(0,\ell_e)$ in the distributional sense, so $\overline u_e$ is affine in \(D_e\).

We now derive the weak equation for $z_e$. Let $\varphi\in H^1(D_e)$ have zero trace on the two end faces. Its extension by zero belongs to $V_0$, so \eqref{eq:weak-problem} gives $\int_{D_e}\nabla u\cdot\nabla\varphi\,dx=0$. Since $\overline u_e'$ is constant,
\[
\int_{D_e}\nabla\overline u_e\cdot\nabla\varphi\,dx
=\overline u_e'\int_{\varepsilon S_e}
  \bigl(\varphi(y,\ell_e)-\varphi(y,0)\bigr)\,dy=0 .
\]
Subtracting gives $\int_{D_e}\nabla z_e\cdot\nabla\varphi\,dx=0$. Since $\varphi$ may have nonzero trace on the lateral boundary, this is the weak form of
\[
-\Delta z_e=0\quad\text{in }D_e,\qquad
\nabla z_e\cdot n=0\quad\text{on }\partial(\varepsilon S_e)\times(0,\ell_e).
\]
By definition, $\int_{\varepsilon S_e}z_e(y,t)\,dy=0$ for almost every $t\in(0,\ell_e)$. If the end at $t=\ell_e$ is a Dirichlet face $\Gamma_i$, then $u(\cdot,\ell_e)=g_i$ and $\overline u_e(\ell_e)=g_i$. Thus $z_e=0$ on $\Gamma_i$.

For $0\leq s\leq a_{\min}$, we remove a length $s$ from each end of the member that meets a core. With $t=0$ at the face of $K_j$, the remaining domain is
\[
D_e(s)=
\begin{cases}
\varepsilon S_e\times(s,\ell_e-s)
  & \text{if the end at $t=\ell_e$ meets a core},\\
\varepsilon S_e\times(s,\ell_e)
  & \text{if the end at $t=\ell_e$ is a Dirichlet face}.
\end{cases}
\]
Thus $D_e(0)=D_e$. Since $s\leq a_{\min}$, each cut lies in an arm or at its interface, and $M_e\subseteq D_e(s)$. We denote the energy of $z_e$ on this domain by
\[
H_e(s)=\int_{D_e(s)}|\nabla z_e|^2\,dx .
\]
Fix $0<s<a_{\min}$ and write $F_t=\varepsilon S_e\times\{t\}$ for the cross-section at axial coordinate $t$. The left cut face of $D_e(s)$ is $F_s$. If the far end of the member meets a core, the right cut face is $F_{\ell_e-s}$. If the far end is a Dirichlet face $\Gamma_i$, it stays fixed at $t=\ell_e$. To compute $H_e(s)$, let $0<b<s$ and define
\[
r_b(t)=
\begin{cases}
0, & 0\leq t\leq s-b,\\
(t-s+b)/b, & s-b<t<s,\\
1, & s\leq t\leq\ell_e .
\end{cases}
\]
If the far end meets a core, we take $\eta_b(t)=r_b(t)r_b(\ell_e-t)$. If the far end is a Dirichlet face, we take $\eta_b(t)=r_b(t)$. In both cases $\eta_b=1$ on $D_e(s)$ and $\eta_b$ vanishes near each end that meets a core. At a Dirichlet end, $z_e=0$. Thus $\eta_b z_e$ has zero trace on both end faces and is an admissible test function in the weak equation for $z_e$. Taking $\varphi=\eta_b z_e$ in the weak equation $\int_{D_e}\nabla z_e\cdot\nabla\varphi\,dx=0$ and expanding $\nabla(\eta_b z_e)$ gives
\[
\int_{D_e}\eta_b|\nabla z_e|^2\,dx
=-\int_{D_e}\eta_b' z_e\,\partial_t z_e\,dx .
\]
Let $B(t)=\int_{\varepsilon S_e}z_e(y,t)\,\partial_t z_e(y,t)\,dy$. On the strip $s-b<t<s$, we have $\eta_b'=1/b$. If there is a right cut, then $\eta_b'=-1/b$ on the strip $\ell_e-s<t<\ell_e-s+b$. The derivative vanishes elsewhere. Hence
\[
\int_{D_e}\eta_b|\nabla z_e|^2\,dx
=-\frac{1}{b}\int_{s-b}^{s}B(t)\,dt
+\begin{cases}
\displaystyle\frac{1}{b}\int_{\ell_e-s}^{\ell_e-s+b}B(t)\,dt
   & \text{if the far end meets a core},\\[5pt]
0  & \text{if the far end is a Dirichlet face}.
\end{cases}
\]
As $b\downarrow0$, the left-hand side tends to $H_e(s)$ by dominated convergence. Since $B\in L^1(0,\ell_e)$, the differentiation theorem for integrals gives the limit of each average for almost every $s$. The left cut contributes $-B(s)$, and the right cut, when present, contributes $B(\ell_e-s)$. These signs agree with the outward normal $\nu$ to $D_e(s)$, since $\partial_\nu z_e=-\partial_t z_e$ on $F_s$ and $\partial_\nu z_e=\partial_t z_e$ on $F_{\ell_e-s}$.

To compute $H_e'(s)$, let $A(t)=\int_{\varepsilon S_e}|\nabla z_e(y,t)|^2\,dy$. By the definition of $D_e(s)$,
\[
H_e(s)=
\begin{cases}
\displaystyle\int_s^{\ell_e-s}A(t)\,dt
   & \text{if the far end meets a core},\\[5pt]
\displaystyle\int_s^{\ell_e}A(t)\,dt
   & \text{if the far end is a Dirichlet face}.
\end{cases}
\]
Since $A\in L^1(0,\ell_e)$, the function $H_e$ is absolutely continuous. Differentiating the lower limit gives $-A(s)$ in both cases. The upper limit $\ell_e-s$ gives the additional term $-A(\ell_e-s)$, whereas the fixed upper limit $\ell_e$ contributes zero. Thus, for almost every $s\in(0,a_{\min})$,
\begin{equation}\label{eq:arm-cut-energy}
H_e(s)=\sum_F\int_F z_e\,\partial_\nu z_e\,ds_F,
\qquad
-H_e'(s)=\sum_F\int_F|\nabla z_e|^2\,ds_F ,
\end{equation}
where both sums contain $F_s$ and also contain $F_{\ell_e-s}$ if the far end meets a core.

For almost every $t\in(0,\ell_e)$, the function $z_e(\cdot,t)$ has mean zero on $F=F_t$. Set $w(\xi)=z_e(\varepsilon\xi,t)$ for $\xi\in S_e$. Then $w\in H^1(S_e)$ and $\int_{S_e}w\,d\xi=0$. By the variational characterization of the first positive Neumann eigenvalue and the definition of $\mu$, we have $\mu^2\int_{S_e}|w|^2\,d\xi\leq\int_{S_e}|\nabla_\xi w|^2\,d\xi$. Since $\nabla_\xi w(\xi)=\varepsilon\nabla_y z_e(\varepsilon\xi,t)$, the change of variables $y=\varepsilon\xi$ gives
\begin{equation}\label{eq:arm-section-poincare}
\norm{z_e}_{L^2(F)}\leq\frac{\varepsilon}{\mu}\norm{\nabla_y z_e}_{L^2(F)} .
\end{equation}
Here $\nabla_y$ denotes the gradient in the cross-section. On each cut face $F$, we have $\partial_\nu z_e=\pm\partial_t z_e$. Hence
\[
\left|\int_F z_e\,\partial_\nu z_e\,ds_F\right|
\leq\frac{\varepsilon}{\mu}\norm{\nabla_y z_e}_{L^2(F)}
                              \norm{\partial_t z_e}_{L^2(F)}
\leq\frac{\varepsilon}{2\mu}\int_F|\nabla z_e|^2\,ds_F .
\]
It follows from \eqref{eq:arm-cut-energy} that $H_e'(s)+(2\mu/\varepsilon)H_e(s)\leq0$. Integrating this inequality gives
\begin{equation}\label{eq:arm-member-decay}
H_e(s)\leq \exp\!\left(-\frac{2\mu s}{\varepsilon}\right)H_e(0)
\qquad\text{for }0\leq s\leq a_{\min}.
\end{equation}
Moreover, the mean of $\partial_t z_e$ is zero on almost every cross-section. Hence $\int_{D_e}\nabla\overline u_e\cdot\nabla z_e\,dx=0$, and $H_e(0)\leq\int_{D_e}|\nabla u|^2\,dx$.

We now construct $v$. Let $\delta=\min\{1,a_0\}\varepsilon$. We take $v=u$ on each core $K_j$ and $v=\overline u_e$ on each remaining member part $M_e$. On an arm of length $a_j$, let $r\in[0,a_j]$ denote the axial distance from its core face. Set $\chi(r)=0$ for $0\leq r\leq a_j-\delta$ and $\chi(r)=(r-a_j+\delta)/\delta$ for $a_j-\delta<r\leq a_j$. On this arm we take $v=u-\chi z_e$. Since $\chi(0)=0$ and $\chi(a_j)=1$, the trace of $v$ equals $u$ at the core face and $\overline u_e$ at the patch interface. Thus the traces agree. Since $v=g$ on $\Gamma_D$ and $\overline u_e$ is affine on $M_e$, we have $v\in V_{\mathrm{net}}$.

Extend $\chi$ by one on $M_e$. Then $u-v=\chi z_e$ on the whole member. On each arm, $\chi$ has axial slope $1/\delta$ for $a_j-\delta<r<a_j$ and is constant elsewhere. Hence $|\nabla\chi|\leq1/\delta$ almost everywhere on the member. Since $\chi$ vanishes within distance $a_{\min}-\delta$ of each core face, the product rule and \eqref{eq:arm-section-poincare} give
\[
\begin{aligned}
\norm{\nabla(u-v)}_{L^2(\Omega_\varepsilon)}^2 \leq 2\sum_e\int_{D_e(a_{\min}-\delta)}
                 \bigl(|\nabla z_e|^2+\delta^{-2}|z_e|^2\bigr)\,dx\leq 2\left(1+\frac{\varepsilon^2}{\mu^2\delta^2}\right)
                 \sum_e H_e(a_{\min}-\delta).
\end{aligned}
\]
The whole members have disjoint interiors, so $\sum_e H_e(0)\leq E$. Applying \eqref{eq:arm-member-decay} with $s=a_{\min}-\delta$ and using $\delta/\varepsilon=\min\{1,a_0\}$, we obtain
\[
\norm{\nabla(u-v)}_{L^2(\Omega_\varepsilon)}^2
\leq C\exp\!\left(-\frac{2\mu a_{\min}}{\varepsilon}\right)E .
\]
Estimate \eqref{eq:continuous-efficiency} now gives \eqref{eq:arm-length-gap}. In two dimensions, each $S_e$ is an interval of length one. On $(0,1)$, a solution of $-\phi''=\alpha^2\phi$ with $\alpha>0$ and $\phi'(0)=0$ is a multiple of $\cos(\alpha x)$. For a nonzero solution, the condition $\phi'(1)=0$ gives $\sin\alpha=0$. Thus the first positive Neumann eigenvalue is $\pi^2$, and $\mu=\pi$.
\end{proof}

\section{Numerical experiments}\label{sec:numerics}

In this section, we compute two-sided energy bounds to study how the discrete gap changes with arm length and patch discretization. On random planar networks, we compare the relative width of the energy interval with the relative energy error of the Kirchhoff graph model.

Let $w$ be the member width in two dimensions and the side length of the square cross-section in three dimensions. Thus $\varepsilon=w$ in two dimensions and $\varepsilon=\sqrt{2}\,w$ in three dimensions. In both cases $\mu/\varepsilon=\pi/w$, so the exponential factor in Theorem \ref{thm:arm-length} for continuous patch fields is $e^{-2\pi a_{\min}/w}$.

\subsection{Computation of the bounds}\label{subsec:numerics-method}
For the conforming computations we use continuous piecewise polynomials of degree $k$ for the patch potentials and divergence-free Raviart--Thomas fields of order $m$ for the fluxes. We use Netgen and NGSolve for meshing and assembly \cite{Schoeberl1997netgen,Schoeberl2014ngsolve} and sparse direct solvers in SciPy. On the simply connected planar patches, the fields in $Q_{j,h}$ are curls of continuous piecewise polynomials of degree $m+1$. The prescribed normal flux determines the tangential derivative of the stream function and thus its boundary values up to a constant. In three dimensions we hybridize the mixed Raviart--Thomas problem with discontinuous pressures and facet multipliers of degree $m$ \cite{ArnoldBrezzi1985}. For a flux in $H(\operatorname{div},\Omega_\varepsilon)$ with zero normal trace on $\Gamma_N$, Green's formula and the maximum principle $|u|\leq\max_i|g_i|$ give a divergence correction of $2\max_i|g_i|\,\|\diver\sigma_h\|_{L^1(\Omega_\varepsilon)}$. We subtract this quantity, at most $10^{-12}$, from the computed lower value.

For the conforming bounds we report the relative width and the efficiency index
\[
r_h=\frac{E_h^+-E_h^-}{E_h^+},\qquad
\eta=\frac{E_h^+-E_h^-}{E_h^+-E}
    =\frac{E_h^+-E_h^-}{\norm{\nabla(u-v_h)}_{L^2(\Omega_\varepsilon)}^2},
\]
where $v_h$ attains $E_h^+$ and the last equality follows from \eqref{eq:network-potential-excess}. In the three-dimensional computations we use the corrected lower value. For reconstructed hybrid fields we use their potential and flux functional values in place of the extrema.

To estimate $\eta$ for a single junction, we intersect the available energy intervals from computations with long arms and high degrees, from solves on the whole domain treated as one patch, and from the independent hybrid discretization in Section \ref{subsec:numerics-hybrid}. For fixed computed bounds, $\eta$ increases with $E$. When the upper reference endpoint is below $E_h^+$, substituting the two endpoints for $E$ therefore gives an interval for $\eta$. For the single junctions we report $\eta$ when the reference uncertainty is within $\pm0.05$ in two dimensions or $\pm0.1$ in three dimensions.

\newcommand{\plotwithaxes}[2]{%
  \begin{tikzpicture}
    \node[anchor=south west,inner sep=0pt] (p) at (0,0) {\includegraphics[width=\linewidth]{#1}};
    \begin{scope}[x={(p.south east)},y={(p.north west)}]
      \foreach \x/\axistext in {#2}
        \node[rotate=90,fill=white,inner sep=1pt,minimum width=.215\linewidth,minimum height=.026\linewidth,font=\small] at (\x,.570) {$\axistext$};
    \end{scope}
  \end{tikzpicture}}

\subsection{Single junctions in two dimensions}\label{subsec:numerics-junctions}
We vary the common arm length $a$ for an L-, a T- and an X-junction with square core $[-w/2,w/2]^2$. The distance from the core centre to each Dirichlet face is fixed at $10w$. The prescribed face values are $(1,0)$, $(1,0,0)$ and $(1,0,0.5,0)$, respectively. We use $k=m=6$ and $h=w/4$ with $20$ levels of geometric refinement towards the re-entrant corners. The computed reference intervals have relative widths below $2\cdot10^{-13}$ before allowance for roundoff.

\begin{figure}[!htbp]
\centering
\includegraphics[width=\textwidth]{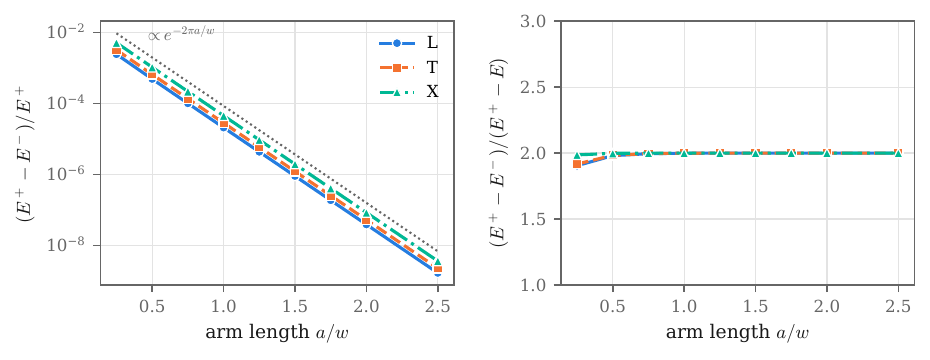}
\caption{Single junctions in two dimensions, $k=m=6$. Left: relative width of the energy interval against the arm length, with the rate $e^{-2\pi a/w}$ of Theorem~\ref{thm:arm-length}. Right: efficiency index.}
\label{fig:decay-2d}
\end{figure}

Over $0.75\leq a/w\leq2.5$, least-squares fits of $\log r_h$ against $a/w$ have slopes $-6.2837$, $-6.2834$ and $-6.2834$ for the L-, T- and X-junctions, respectively (Figure \ref{fig:decay-2d}). These slopes are close to $-2\pi$, the coefficient of $a/w$ in the exponent of the continuous upper bound in Theorem \ref{thm:arm-length}. At $a=w$ the relative widths range from $2.1\cdot10^{-5}$ to $4.5\cdot10^{-5}$ (Table \ref{tab:junctions-2d}), while the Kirchhoff graph with nodes at the junction centres has relative energy errors from $1.3\cdot10^{-2}$ to $2.2\cdot10^{-2}$.

\begin{table}[!htbp]
\centering\small
\begin{tabular}{|r|cc|cc|cc|}
\hline
 & \multicolumn{2}{c|}{L-junction} & \multicolumn{2}{c|}{T-junction} & \multicolumn{2}{c|}{X-junction}\\
\cline{2-7}
$a/w$ & $r_h$ & $\eta$ & $r_h$ & $\eta$ & $r_h$ & $\eta$\\
\hline
0.25 & $2.4\times10^{-3}$ & 1.90 & $3.2\times10^{-3}$ & 1.92 & $5.1\times10^{-3}$ & 1.99\\
0.5 & $4.9\times10^{-4}$ & 1.98 & $6.6\times10^{-4}$ & 1.98 & $1.1\times10^{-3}$ & 2.00\\
0.75 & $1.0\times10^{-4}$ & 2.00 & $1.4\times10^{-4}$ & 2.00 & $2.2\times10^{-4}$ & 2.00\\
1 & $2.1\times10^{-5}$ & 2.00 & $2.8\times10^{-5}$ & 2.00 & $4.5\times10^{-5}$ & 2.00\\
1.5 & $9.1\times10^{-7}$ & 2.00 & $1.2\times10^{-6}$ & 2.00 & $2.0\times10^{-6}$ & 2.00\\
2 & $3.9\times10^{-8}$ & 2.00 & $5.3\times10^{-8}$ & 2.00 & $8.5\times10^{-8}$ & 2.00\\
2.5 & $1.7\times10^{-9}$ & 2.00 & $2.3\times10^{-9}$ & 2.00 & $3.7\times10^{-9}$ & 2.00\\
\hline
\end{tabular}
\caption{Relative width $r_h$ and efficiency index $\eta$ as the planar junction arms are lengthened.}
\label{tab:junctions-2d}
\end{table}

\begin{remark}\label{rem:midpoint}
The signed difference between the midpoint and $E$, divided by the gap, is $1/\eta-1/2$. Thus the values of $\eta$ close to $2$ in Table \ref{tab:junctions-2d} indicate that the upper and lower errors nearly cancel in the midpoint.
\end{remark}
\subsection{Efficiency on quasi-uniform patch meshes}\label{subsec:numerics-discrete}
\begin{figure}[!htbp]
\centering
\includegraphics[width=\textwidth]{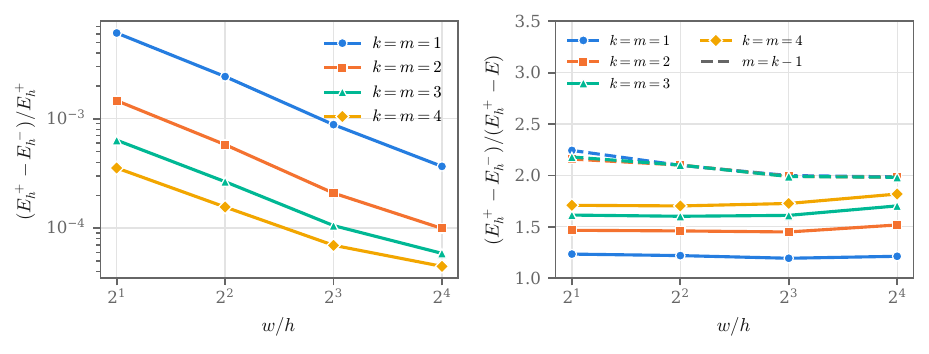}
\caption{T-junction with $a=w$ on quasi-uniform patch meshes: relative width for $m=k$ (left) and efficiency index (right) against $w/h$; dashed lines: $m=k-1$.}
\label{fig:discrete-2d}
\end{figure}

We fix $a=w$ and vary the mesh size and polynomial degree to examine the discrete efficiency estimate in Theorem \ref{thm:discrete-efficiency}. For the planar T-junction we use $w/h=2,4,8,16$ and $m=k=1,\ldots,4$. The relative width decreases under refinement and the efficiency index stays between $1.19$ and $1.82$ (Figure \ref{fig:discrete-2d}). The three dashed curves use $m=k-1$, outside the degree assumption of the theorem, and give indices from $1.98$ to $2.24$. For the spatial corner with three orthogonal members described in Section \ref{subsec:numerics-3d}, the eight entries in Table \ref{tab:discrete-3d} give indices from $1.15$ to $1.49$.

\begin{table}[!htbp]
\centering\small
\begin{tabular}{|c|c|c|c|}
\hline
$k=m$ & $h=w/2$ & $h=w/3$ & $h=w/4$\\
\hline
1 & $1.1\times10^{-2}$ (1.16) & $8.5\times10^{-3}$ (1.15) & $4.6\times10^{-3}$ (1.17)\\
2 & $2.7\times10^{-3}$ (1.32) & $1.8\times10^{-3}$ (1.35) & $1.0\times10^{-3}$ (1.37)\\
3 & $1.1\times10^{-3}$ (1.45) & $7.7\times10^{-4}$ (1.49) & --\\
\hline
\end{tabular}
\caption{Relative width $r_h$ and efficiency index $\eta$ (in parentheses) for the spatial corner at $a=w$ on quasi-uniform tetrahedral meshes. A dash denotes an unreported value.}
\label{tab:discrete-3d}
\end{table}




\subsection{Random networks}\label{subsec:numerics-networks}
We compare the energy bounds with the Kirchhoff graph approximation on random planar networks in square windows $[0,W]^2$. We clip a pruned Delaunay graph to each window. Its vertices come from Poisson-disc points with minimum separation $0.8$, and edges are removed at random and to exclude angles below $40^\circ$. Each retained edge gives a member of width $\varepsilon$. Each core is formed from the convex polygon through the corners of its incident arms, with the corners adjusted to avoid overlap. Load case X prescribes $u=1$ on the left Dirichlet faces and $u=0$ on the right. Load case Y prescribes $u=1$ on the bottom Dirichlet faces and $u=0$ on the top. We use $W=8,14,22,30$ for $\varepsilon=0.04$ and $W=14,22$ for $\varepsilon=0.02,0.01$. The networks contain $70$ to $908$ junctions of valence $2$ to $7$. We take $a=\varepsilon$, $k=m=2$ and $h=\varepsilon/3$, with six levels of refinement towards the core corners.

\begin{table}[!htbp]
\centering\small
\begin{tabular}{|r|r|c|c|c|c|}
\hline
$\varepsilon$ & Junctions & $\max r_h$ & $\eta$ & Kirchhoff error/$r_h$ & Corrected error/$r_h$\\
\hline
0.04 & 70 & $9.9\times10^{-6}$ & 1.73 & 3885--3938 & 2794--2805\\
0.04 & 201 & $9.5\times10^{-6}$ & 1.71--1.72 & 4157--4390 & 3035--3194\\
0.04 & 496 & $9.2\times10^{-6}$ & 1.72 & 4236--4291 & 3048--3104\\
0.04 & 908 & $9.1\times10^{-6}$ & 1.72 & 4347--4364 & 3158--3175\\
\hline
0.02 & 202 & $4.6\times10^{-6}$ & 1.71--1.72 & 4342--4454 & 3155--3215\\
0.02 & 497 & $4.5\times10^{-6}$ & 1.72 & 4353--4409 & 3119--3165\\
\hline
0.01 & 204 & $2.3\times10^{-6}$ & 1.71--1.72 & 4415--4452 & 3187--3211\\
0.01 & 498 & $2.2\times10^{-6}$ & 1.72 & 4424--4449 & 3164--3184\\
\hline
\end{tabular}
\caption{Random planar networks at $a=\varepsilon$ and $k=m=2$. The maximum relative width is taken over the two load cases. The last three columns give the efficiency indices and the ratios of the relative graph errors to $r_h$ for the two loads.}
\label{tab:random-2d}
\end{table}

The reference computations use $a=3\varepsilon$, $k=m=4$ and $16$ refinement levels. The relative separation of their endpoints is at most $1.2\cdot10^{-10}$. In three of the $22$ reference computations, all at $\varepsilon=0.01$, the lower value exceeds the upper by at most $5\cdot10^{-11}$ in relative terms. Since each reversed pair gives an empty reference interval, we report the efficiency indices at this width as numerical estimates.


\begin{figure}[!htbp]
\centering
\includegraphics[width=\textwidth]{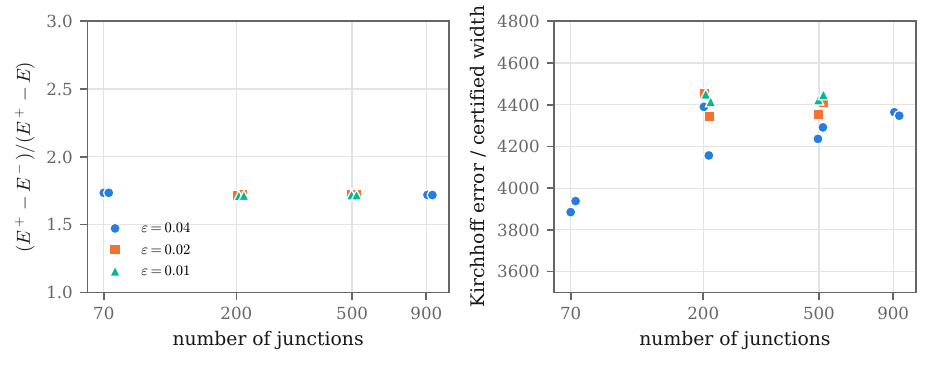}
\caption{Random networks: efficiency index (left) and ratio of the relative error of the Kirchhoff graph model to the relative width of the certified interval (right) against the number of junctions; both load cases.}
\label{fig:random-2d}
\end{figure}

For each of the two window sizes tested at all three member widths, halving $\varepsilon$ approximately halves $r_h$ (Table \ref{tab:random-2d}). The efficiency index varies from $1.71$ to $1.73$ across the networks and loads in Figure \ref{fig:random-2d}. Shortening the graph members by $0.142\varepsilon$ at each junction end, as fitted on a regular honeycomb, reduces the graph error for every network and load shown. The corrected relative errors range from $2794$ to $3215$ times the relative width.

\subsection{Junctions in three dimensions}\label{subsec:numerics-3d}
We vary the common arm length $a$ for a corner of three orthogonal members, a planar T-junction and a six-member junction. Each member has a square cross-section of side $w$. The distance from the junction centre to each Dirichlet face is $8w$, and the face values are $(1,0,0)$, $(1,0,0)$ and $(1,0,0.5,0,0.25,0)$, respectively. We take $k=m=3$ and $h=w/2$. The tensor-product meshes have three layers graded towards the re-entrant edges with ratio $0.2$ and are split into tetrahedra, giving $8\times10^3$ to $1.7\times10^4$ tetrahedra per patch. The reference intervals have relative widths between $4\times10^{-6}$ and $8\times10^{-6}$, so we report $\eta$ only for $a\leq0.75w$.

\begin{figure}[!htbp]
\centering
\includegraphics[width=\textwidth]{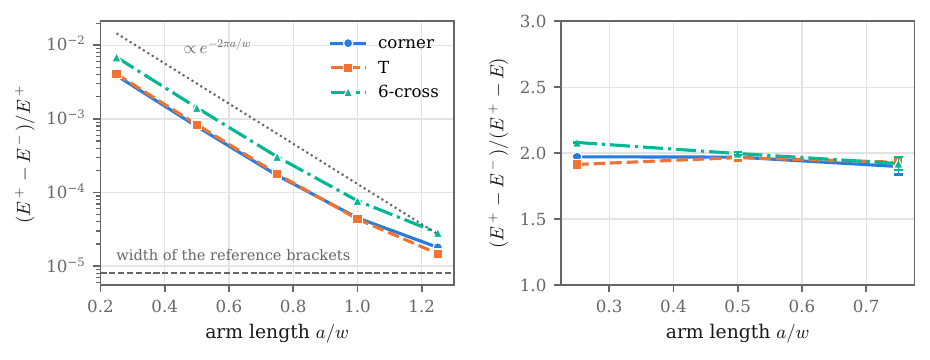}
\caption{Junctions in three dimensions, $k=m=3$ on graded tetrahedral meshes. Left: relative width against the arm length, with the rate $e^{-2\pi a/w}$. Right: efficiency index with the uncertainty due to the reference interval.}
\label{fig:decay-3d}
\end{figure}

In Fig.~\ref{fig:decay-3d}, fits of $\log r_h$ over $0.25\leq a/w\leq0.75$ have slopes $-6.25$, $-6.25$ and $-6.23$. The decrease slows for longer arms. The central estimates of $\eta$ range from $1.90$ to $2.08$. At $a=w$ the relative widths are between $4\times10^{-5}$ and $8\times10^{-5}$, compared with relative energy errors of $1.6\times10^{-2}$ to $3.1\times10^{-2}$ for the Kirchhoff graph model.

\subsection{Hybrid discretizations of the patch problems}\label{subsec:numerics-hybrid}
We also solved the single-junction patch problems with the LDG-H method \cite{CockburnGopalakrishnanLazarov2009} in HyperHDG \cite{Rupp2022hypergraph} on tensor-product box meshes. We average the locally postprocessed potential \cite{Stenberg1991} at the Gauss--Lobatto nodes \cite{KarakashianPascal2003} and impose the prescribed interface values. For the flux, we use a tensor-product Raviart--Thomas reconstruction of the numerical flux, average its normal components on interior faces, restore element balance on the dual graph and correct the interior coefficients to obtain a divergence-free field. By Theorem \ref{thm:network-energy-bounds}, evaluating the two functionals on these admissible fields gives an energy interval.

For the planar single junctions, the relative widths obtained by the two methods agree to about three significant digits. For the spatial corner at $a=w$, the relative widths are $3.9\times10^{-5}$ with the hybrid reconstruction and $4.5\times10^{-5}$ with the conforming method. In a separate test on perturbed grids with up to $1024$ junctions, including dead ends, corners, T- and X-junctions with core sides from $w$ to $3w$, the reconstructed fields give efficiency indices from $1.999$ to $2.000$ at $a=w$.

\section{Conclusion}\label{sec:conclusion}

We have shown that local patch problems and two skeleton problems suffice to bound the exact diffusion energy from above and below. For the discrete optimizers, the gap equals $\int_{\Omega_\varepsilon}|\sigma_h+\nabla v_h|^2\,dx$, so its patch and member contributions can be evaluated without solving the full diffusion problem. In both the continuous and discrete spaces, the gap is equivalent to the best squared gradient error, uniformly in the member width and in the size and shape of the junction cores. For $m\geq k\geq1$ on shape-regular patch meshes, the equivalence is also uniform in the mesh size and the polynomial degrees. For continuous patch fields, the gap satisfies $E^+-E^-\leq CE\exp(-2\mu a_{\min}/\varepsilon)$. On the random planar networks, halving the member width at fixed window size approximately halved the relative gap, while the efficiency index varied little across the two load cases. On the single junctions, the reconstructed hybrid fields gave interval widths close to those obtained with conforming patch fields.

Natural extensions include variable conductivity, sources and lateral fluxes on the members, and local refinement guided by the contributions to the gap. For beam networks, the main open problem is to construct exactly symmetric equilibrated stresses on the patches and prove an inf--sup condition on the arms that is uniform in the member width.

\subsection*{Code availability} The codes for all experiments in Section~\ref{sec:numerics}, based on NGSolve \cite{Schoeberl2014ngsolve} and on HyperHDG \cite{Rupp2022hypergraph}, are available at \url{[https://github.com/AndreasRupp/skeleton-energy-bounds]}.

\bibliographystyle{siam}
\bibliography{main}

@article{AmosovPanasenko2022,
    AUTHOR = {Amosov, A. A. and Panasenko, Grigory P.},
     TITLE = {Partial decomposition of a domain containing thin tubes for
              solving the diffusion equation},
   JOURNAL = {J. Math. Sci. (N.Y.)},
  FJOURNAL = {Journal of Mathematical Sciences (New York)},
    VOLUME = {264},
      YEAR = {2022},
    NUMBER = {5},
     PAGES = {514--524},
      ISSN = {1072-3374,1573-8795},
   MRCLASS = {35K10},
  MRNUMBER = {4466315},
       DOI = {10.1007/s10958-022-06014-4},
       URL = {https://doi.org/10.1007/s10958-022-06014-4},
}

@article{MartinSkvortsov2023,
    AUTHOR = {Martin, P. A. and Skvortsov, A. T.},
     TITLE = {Steady state diffusion in tubular structures: assessment of
              one-dimensional models},
   JOURNAL = {European J. Appl. Math.},
  FJOURNAL = {European Journal of Applied Mathematics},
    VOLUME = {34},
      YEAR = {2023},
    NUMBER = {2},
     PAGES = {262--279},
      ISSN = {0956-7925,1469-4425},
   MRCLASS = {35J25 (35G15 35Q92)},
  MRNUMBER = {4565384},
       DOI = {10.1017/s0956792522000110},
       URL = {https://doi.org/10.1017/s0956792522000110},
}

@article{CaiZhang2012,
    AUTHOR = {Cai, Zhiqiang and Zhang, Shun},
     TITLE = {Robust equilibrated residual error estimator for diffusion
              problems: conforming elements},
   JOURNAL = {SIAM J. Numer. Anal.},
  FJOURNAL = {SIAM Journal on Numerical Analysis},
    VOLUME = {50},
      YEAR = {2012},
    NUMBER = {1},
     PAGES = {151--170},
      ISSN = {0036-1429,1095-7170},
   MRCLASS = {65N30 (65N15)},
  MRNUMBER = {2888308},
MRREVIEWER = {Manfred\ Dobrowolski},
       DOI = {10.1137/100803857},
       URL = {https://doi.org/10.1137/100803857},
}

@article{ErnVohralik2020,
    AUTHOR = {Ern, Alexandre and Vohral\'ik, Martin},
     TITLE = {Stable broken {$H^1$} and {$H({\rm div})$} polynomial
              extensions for polynomial-degree-robust potential and flux
              reconstruction in three space dimensions},
   JOURNAL = {Math. Comp.},
  FJOURNAL = {Mathematics of Computation},
    VOLUME = {89},
      YEAR = {2020},
    NUMBER = {322},
     PAGES = {551--594},
      ISSN = {0025-5718,1088-6842},
   MRCLASS = {65N15 (65N30 76M10)},
  MRNUMBER = {4044442},
MRREVIEWER = {Riccardo\ Sacco},
       DOI = {10.1090/mcom/3482},
       URL = {https://doi.org/10.1090/mcom/3482},
}

@article{ErnGudiSmearsVohralik2022,
    AUTHOR = {Ern, Alexandre and Gudi, Thirupathi and Smears, Iain and
              Vohral\'ik, Martin},
     TITLE = {Equivalence of local- and global-best approximations, a simple
              stable local commuting projector, and optimal {$hp$}
              approximation estimates in {$\bold H({\rm div})$}},
   JOURNAL = {IMA J. Numer. Anal.},
  FJOURNAL = {IMA Journal of Numerical Analysis},
    VOLUME = {42},
      YEAR = {2022},
    NUMBER = {2},
     PAGES = {1023--1049},
      ISSN = {0272-4979,1464-3642},
   MRCLASS = {65N30 (65N15)},
  MRNUMBER = {4410735},
       DOI = {10.1093/imanum/draa103},
       URL = {https://doi.org/10.1093/imanum/draa103},
}

@article{FreidlinWentzell1993,
    AUTHOR = {Freidlin, Mark I. and Wentzell, Alexander D.},
     TITLE = {Diffusion processes on graphs and the averaging principle},
   JOURNAL = {Ann. Probab.},
  FJOURNAL = {The Annals of Probability},
    VOLUME = {21},
      YEAR = {1993},
    NUMBER = {4},
     PAGES = {2215--2245},
      ISSN = {0091-1798,2168-894X},
   MRCLASS = {60H10 (58G32 60F17 60J60)},
  MRNUMBER = {1245308},
MRREVIEWER = {Vigirdas\ Mackevi\v cius},
       URL =
              {http://links.jstor.org/sici?sici=0091-1798(199310)21:4<2215:DPOGAT>2.0.CO;2-G&origin=MSN},
}

@article{RubinsteinSchatzman2001,
    AUTHOR = {Rubinstein, Jacob and Schatzman, Michelle},
     TITLE = {Variational problems on multiply connected thin strips. {I}.
              {B}asic estimates and convergence of the {L}aplacian spectrum},
   JOURNAL = {Arch. Ration. Mech. Anal.},
  FJOURNAL = {Archive for Rational Mechanics and Analysis},
    VOLUME = {160},
      YEAR = {2001},
    NUMBER = {4},
     PAGES = {271--308},
      ISSN = {0003-9527,1432-0673},
   MRCLASS = {35A15 (35P15 35Q40 49S05 58E30)},
  MRNUMBER = {1869667},
MRREVIEWER = {Vicen\c tiu\ D.\ R\u adulescu},
       DOI = {10.1007/s002050100164},
       URL = {https://doi.org/10.1007/s002050100164},
}

@article{BraessPillweinSchoeberl2009,
    AUTHOR = {Braess, Dietrich and Pillwein, Veronika and Sch\"oberl,
              Joachim},
     TITLE = {Equilibrated residual error estimates are {$p$}-robust},
   JOURNAL = {Comput. Methods Appl. Mech. Engrg.},
  FJOURNAL = {Computer Methods in Applied Mechanics and Engineering},
    VOLUME = {198},
      YEAR = {2009},
    NUMBER = {13-14},
     PAGES = {1189--1197},
      ISSN = {0045-7825,1879-2138},
   MRCLASS = {65N15 (65N30)},
  MRNUMBER = {2500243},
MRREVIEWER = {Mohammad\ Asadzadeh},
       DOI = {10.1016/j.cma.2008.12.010},
       URL = {https://doi.org/10.1016/j.cma.2008.12.010},
}

@article{Panasenko1998,
    AUTHOR = {Panasenko, Grigory P.},
     TITLE = {Method of asymptotic partial decomposition of domain},
   JOURNAL = {Math. Models Methods Appl. Sci.},
  FJOURNAL = {Mathematical Models and Methods in Applied Sciences},
    VOLUME = {8},
      YEAR = {1998},
    NUMBER = {1},
     PAGES = {139--156},
      ISSN = {0218-2025,1793-6314},
   MRCLASS = {35B25 (35J99 65N55 73B27)},
  MRNUMBER = {1612012},
MRREVIEWER = {Peregrina\ Quintela Est\'evez},
       DOI = {10.1142/S021820259800007X},
       URL = {https://doi.org/10.1142/S021820259800007X},
}

@article{Viallon2015,
    AUTHOR = {Viallon, Marie-Claude},
     TITLE = {Error estimate for a finite volume scheme in a geometrical
              multi-scale domain},
   JOURNAL = {ESAIM Math. Model. Numer. Anal.},
  FJOURNAL = {ESAIM. Mathematical Modelling and Numerical Analysis},
    VOLUME = {49},
      YEAR = {2015},
    NUMBER = {2},
     PAGES = {529--550},
      ISSN = {2822-7840,2804-7214},
   MRCLASS = {65N08 (35J25 65N15 74S10)},
  MRNUMBER = {3342216},
MRREVIEWER = {Abdallah\ Bradji},
       DOI = {10.1051/m2an/2014042},
       URL = {https://doi.org/10.1051/m2an/2014042},
}

@article{PanasenkoViallon2022,
    AUTHOR = {Panasenko, Grigory P. and Viallon, Marie-Claude},
     TITLE = {Method of asymptotic partial decomposition with discontinuous
              junctions},
   JOURNAL = {Comput. Math. Appl.},
  FJOURNAL = {Computers \& Mathematics with Applications. An International
              Journal},
    VOLUME = {105},
      YEAR = {2022},
     PAGES = {75--93},
      ISSN = {0898-1221,1873-7668},
   MRCLASS = {74K10 (74F05 74G10)},
  MRNUMBER = {4348269},
MRREVIEWER = {Jos\'e\ M.\ Rodr\'iguez Seijo},
       DOI = {10.1016/j.camwa.2021.11.017},
       URL = {https://doi.org/10.1016/j.camwa.2021.11.017},
}

@article{PragerSynge1947,
    AUTHOR = {Prager, W. and Synge, J. L.},
     TITLE = {Approximations in elasticity based on the concept of function
              space},
   JOURNAL = {Quart. Appl. Math.},
  FJOURNAL = {Quarterly of Applied Mathematics},
    VOLUME = {5},
      YEAR = {1947},
     PAGES = {241--269},
      ISSN = {0033-569X,1552-4485},
   MRCLASS = {73.2X},
  MRNUMBER = {25902},
MRREVIEWER = {E.\ Reissner},
       DOI = {10.1090/qam/25902},
       URL = {https://doi.org/10.1090/qam/25902},
}

@incollection{BartelsKaltenbach2024,
    AUTHOR = {Bartels, S\"oren and Kaltenbach, Alex},
     TITLE = {Exact a posteriori error control for variational problems {\it
              via} convex duality and explicit flux reconstruction},
 BOOKTITLE = {Error control, adaptive discretizations, and applications.
              {P}art 1},
    SERIES = {Adv. Appl. Mech.},
    VOLUME = {58},
     PAGES = {295--375},
 PUBLISHER = {Academic Press, San Diego, CA},
      YEAR = {2024},
      ISBN = {978-0-443-29448-8},
   MRCLASS = {65N15},
  MRNUMBER = {4886267},
}

@article{ErnVohralik2015,
    AUTHOR = {Ern, Alexandre and Vohral\'ik, Martin},
     TITLE = {Polynomial-degree-robust a posteriori estimates in a unified
              setting for conforming, nonconforming, discontinuous
              {G}alerkin, and mixed discretizations},
   JOURNAL = {SIAM J. Numer. Anal.},
  FJOURNAL = {SIAM Journal on Numerical Analysis},
    VOLUME = {53},
      YEAR = {2015},
    NUMBER = {2},
     PAGES = {1058--1081},
      ISSN = {0036-1429,1095-7170},
   MRCLASS = {65N30 (65N15)},
  MRNUMBER = {3335498},
MRREVIEWER = {Dominic\ Breit},
       DOI = {10.1137/130950100},
       URL = {https://doi.org/10.1137/130950100},
}

@article{Rupp2022hypergraph,
    AUTHOR = {Rupp, Andreas and Gahn, Markus and Kanschat, Guido},
     TITLE = {Partial differential equations on hypergraphs and networks of
              surfaces: derivation and hybrid discretizations},
   JOURNAL = {ESAIM Math. Model. Numer. Anal.},
  FJOURNAL = {ESAIM. Mathematical Modelling and Numerical Analysis},
    VOLUME = {56},
      YEAR = {2022},
    NUMBER = {2},
     PAGES = {505--528},
      ISSN = {2822-7840,2804-7214},
   MRCLASS = {65N30 (53Z99 57N99)},
  MRNUMBER = {4385103},
       DOI = {10.1051/m2an/2022011},
       URL = {https://doi.org/10.1051/m2an/2022011},
}

@article{HauckMalqvistRupp2025timoshenko,
    AUTHOR = {Hauck, Moritz and M\aa lqvist, Axel and Rupp, Andreas},
     TITLE = {Arbitrary order approximations at constant cost for
              {T}imoshenko beam network models},
   JOURNAL = {ESAIM Math. Model. Numer. Anal.},
  FJOURNAL = {ESAIM. Mathematical Modelling and Numerical Analysis},
    VOLUME = {59},
      YEAR = {2025},
    NUMBER = {6},
     PAGES = {3107--3130},
      ISSN = {2822-7840,2804-7214},
   MRCLASS = {65N30 (05C50 65N12 65N55)},
  MRNUMBER = {4989258},
       DOI = {10.1051/m2an/2025085},
       URL = {https://doi.org/10.1051/m2an/2025085},
}

@article{RepinSauterSmolianski2004, 
    AUTHOR = {Repin, Sergey and Sauter, Stefan and Smolianski, Anton},
     TITLE = {A posteriori estimation of dimension reduction errors for
              elliptic problems on thin domains},
   JOURNAL = {SIAM J. Numer. Anal.},
  FJOURNAL = {SIAM Journal on Numerical Analysis},
    VOLUME = {42},
      YEAR = {2004},
    NUMBER = {4},
     PAGES = {1435--1451},
      ISSN = {0036-1429,1095-7170},
   MRCLASS = {35J20 (35J25 65N15 65N30)},
  MRNUMBER = {2114285},
       DOI = {10.1137/030602381},
       URL = {https://doi.org/10.1137/030602381},
}

@book{RepinSauter2020, 
    AUTHOR = {Repin, Sergey I. and Sauter, Stefan A.},
     TITLE = {Accuracy of mathematical models---dimension reduction,
              homogenization, and simplification},
    SERIES = {EMS Tracts in Mathematics},
    VOLUME = {33},
 PUBLISHER = {European Mathematical Society (EMS), Z\"urich},
      YEAR = {[2020] \copyright 2020},
     PAGES = {xvi+317},
      ISBN = {978-3-03719-206-1},
   MRCLASS = {35-02 (35J20 35J50 35J60 35J88 49J45 65N15 74K20)},
  MRNUMBER = {4391421},
}

@article{BabuskaSchwab1996,
    AUTHOR = {Babuška, I. and Schwab, C.},
     TITLE = {A posteriori error estimation for hierarchic models of
              elliptic boundary value problems on thin domains},
   JOURNAL = {SIAM J. Numer. Anal.},
  FJOURNAL = {SIAM Journal on Numerical Analysis},
    VOLUME = {33},
      YEAR = {1996},
    NUMBER = {1},
     PAGES = {221--246},
      ISSN = {0036-1429},
   MRCLASS = {65N15 (65N30 80-08 80A20)},
  MRNUMBER = {1377252},
MRREVIEWER = {Charles\ I.\ Goldstein},
       DOI = {10.1137/0733013},
       URL = {https://doi.org/10.1137/0733013},
}

@article{Schwab1996plate,
    AUTHOR = {Schwab, C.},
     TITLE = {A posteriori modeling error estimation for hierarchic plate
              models},
   JOURNAL = {Numer. Math.},
  FJOURNAL = {Numerische Mathematik},
    VOLUME = {74},
      YEAR = {1996},
    NUMBER = {2},
     PAGES = {221--259},
      ISSN = {0029-599X,0945-3245},
   MRCLASS = {73K10 (65N30 73V25)},
  MRNUMBER = {1403898},
MRREVIEWER = {Annie\ Raoult},
       DOI = {10.1007/s002110050215},
       URL = {https://doi.org/10.1007/s002110050215},
}

@article{Ainsworth1998,
    AUTHOR = {Ainsworth, Mark},
     TITLE = {A posteriori error estimation for fully discrete hierarchic
              models of elliptic boundary value problems on thin domains},
   JOURNAL = {Numer. Math.},
  FJOURNAL = {Numerische Mathematik},
    VOLUME = {80},
      YEAR = {1998},
    NUMBER = {3},
     PAGES = {325--362},
      ISSN = {0029-599X,0945-3245},
   MRCLASS = {65N15 (65N30 73V05 80A20)},
  MRNUMBER = {1648883},
MRREVIEWER = {Anna-Margarete\ S\"andig},
       DOI = {10.1007/s002110050370},
       URL = {https://doi.org/10.1007/s002110050370},
}

@article{Varela2023mixeddim,
    AUTHOR = {Varela, Jhabriel and Ahmed, Elyes and Keilegavlen, Eirik and
              Nordbotten, Jan M. and Radu, Florin A.},
     TITLE = {{\it {A} posteriori} error estimates for hierarchical
              mixed-dimensional elliptic equations},
   JOURNAL = {J. Numer. Math.},
  FJOURNAL = {Journal of Numerical Mathematics},
    VOLUME = {31},
      YEAR = {2023},
    NUMBER = {4},
     PAGES = {247--280},
      ISSN = {1570-2820,1569-3953},
   MRCLASS = {65N15 (35J20 35Q86 76S05)},
  MRNUMBER = {4673494},
       DOI = {10.1515/jnma-2022-0038},
       URL = {https://doi.org/10.1515/jnma-2022-0038},
}

@article{Schoeberl1997netgen,
  author  = {Sch\"oberl, Joachim},
  title   = {{NETGEN}: An advancing front {2D/3D}-mesh generator based on abstract rules},
  journal = {Comput. Vis. Sci.},
  volume  = {1},
  number  = {1},
  pages   = {41--52},
  year    = {1997},
  doi     = {10.1007/s007910050004},
}

@techreport{Schoeberl2014ngsolve,
  author      = {Sch\"oberl, Joachim},
  title       = {{C++11} implementation of finite elements in {NGSolve}},
  institution = {Institute for Analysis and Scientific Computing, Vienna University of Technology},
  type        = {ASC Report},
  number      = {30},
  year        = {2014},
}

@article{ArnoldBrezzi1985,
    AUTHOR = {Arnold, D. N. and Brezzi, F.},
     TITLE = {Mixed and nonconforming finite element methods:
              implementation, postprocessing and error estimates},
   JOURNAL = {RAIRO Mod\'el. Math. Anal. Num\'er.},
  FJOURNAL = {RAIRO Mod\'elisation Math\'ematique et Analyse Num\'erique},
    VOLUME = {19},
      YEAR = {1985},
    NUMBER = {1},
     PAGES = {7--32},
      ISSN = {0764-583X,1290-3841},
   MRCLASS = {65N30},
  MRNUMBER = {813687},
       DOI = {10.1051/m2an/1985190100071},
       URL = {https://doi.org/10.1051/m2an/1985190100071},
}

@article{CockburnGopalakrishnanLazarov2009,
    AUTHOR = {Cockburn, Bernardo and Gopalakrishnan, Jayadeep and Lazarov,
              Raytcho},
     TITLE = {Unified hybridization of discontinuous {G}alerkin, mixed, and
              continuous {G}alerkin methods for second order elliptic
              problems},
   JOURNAL = {SIAM J. Numer. Anal.},
  FJOURNAL = {SIAM Journal on Numerical Analysis},
    VOLUME = {47},
      YEAR = {2009},
    NUMBER = {2},
     PAGES = {1319--1365},
      ISSN = {0036-1429,1095-7170},
   MRCLASS = {65N30},
  MRNUMBER = {2485455},
MRREVIEWER = {Jose\ Luis\ Gracia},
       DOI = {10.1137/070706616},
       URL = {https://doi.org/10.1137/070706616},
}

@article{Stenberg1991,
    AUTHOR = {Stenberg, Rolf},
     TITLE = {Postprocessing schemes for some mixed finite elements},
   JOURNAL = {RAIRO Mod\'el. Math. Anal. Num\'er.},
  FJOURNAL = {RAIRO Mod\'elisation Math\'ematique et Analyse Num\'erique},
    VOLUME = {25},
      YEAR = {1991},
    NUMBER = {1},
     PAGES = {151--167},
      ISSN = {0764-583X},
   MRCLASS = {65N30 (73V05)},
  MRNUMBER = {1086845},
MRREVIEWER = {Jike\ Wu},
       DOI = {10.1051/m2an/1991250101511},
       URL = {https://doi.org/10.1051/m2an/1991250101511},
}

@article{KarakashianPascal2003,
    AUTHOR = {Karakashian, Ohannes A. and Pascal, Frederic},
     TITLE = {A posteriori error estimates for a discontinuous {G}alerkin
              approximation of second-order elliptic problems},
   JOURNAL = {SIAM J. Numer. Anal.},
  FJOURNAL = {SIAM Journal on Numerical Analysis},
    VOLUME = {41},
      YEAR = {2003},
    NUMBER = {6},
     PAGES = {2374--2399},
      ISSN = {0036-1429,1095-7170},
   MRCLASS = {65N15 (65N30 65N50 65N55)},
  MRNUMBER = {2034620},
MRREVIEWER = {M.\ M.\ Sussman},
       DOI = {10.1137/S0036142902405217},
       URL = {https://doi.org/10.1137/S0036142902405217},
}

\end{document}